\documentclass[11pt,a4paper]{article}
\usepackage[T1]{fontenc}
\usepackage{lmodern}
\usepackage[width=160mm,height=242mm,top=27mm,footskip=12mm,headsep=6mm]{geometry}
\usepackage{amsmath,amssymb,amsthm}
\usepackage{booktabs}
\usepackage{microtype}
\usepackage{fancyhdr}
\usepackage[hidelinks,bookmarksnumbered,pdfencoding=auto]{hyperref}
\hypersetup{pdftitle={An Erd\H{o}s--Hajnal conjecture on ordered rainbow triangles and its applications},
 pdfsubject={Extremal graph theory and hypergraph Ramsey numbers}}
\newtheorem{theorem}{Theorem}[section]
\newtheorem*{conjecture}{Conjecture}
\newtheorem{lemma}[theorem]{Lemma}

\newtheorem{corollary}[theorem]{Corollary}
\newcommand{\I}{\mathrm{I}}
\newcommand{\II}{\mathrm{II}}
\newcommand{\III}{\mathrm{III}}

\newcommand{\head}[1]{\par\medskip\noindent\textit{#1.}\enspace\ignorespaces}
\newcommand{\calS}{\mathcal S}
\AtBeginDocument{%
  \setlength{\abovedisplayskip}{8pt plus 2pt minus 3pt}%
  \setlength{\belowdisplayskip}{8pt plus 2pt minus 3pt}%
  \setlength{\abovedisplayshortskip}{1pt plus 2pt}%
  \setlength{\belowdisplayshortskip}{5pt plus 2pt minus 2pt}%
}
\begin{document}
\thispagestyle{plain}

\title{\bfseries\Large An Erd\H{o}s--Hajnal conjecture on ordered rainbow triangles\\ and its applications}

\author{
Jianfeng Hou\thanks{Email: jfhou@fzu.edu.cn}, \qquad Hongbin Zhao\thanks{Email: hbzhao2024@163.com}\\
\small Center for Discrete Mathematics, Fuzhou University, Fuzhou, Fujian, China
}
\date{}

\maketitle

\begin{abstract}
In 1972, Erd\H{o}s and Hajnal conjectured that every three-colouring of the pairs of $[n]$ has at most $g(n)$ triples $i<j<k$ with $ij$, $jk$ and $ik$ coloured I, II and III, respectively, where $g(n)$ counts the edges of the iterated balanced complete tripartite $3$-graph on $n$ vertices. We prove this conjecture for every $n$. Moreover, for $n\ge449$, every extremal colouring admits a balanced partition into three consecutive intervals, with all cross pairs coloured as prescribed and an extremal colouring on each interval.
We apply our results to hypergraph Ramsey numbers and uniform Tur\'an density. First, for every sufficiently large $N$ there is an $N$-vertex $3$-graph with independence number $O(\log N)$ in which every set of $s$ vertices spans at most $g(s)$ edges, simultaneously for all $s$, proving the logarithmic bound conjectured by Erd\H{o}s and Hajnal. Second, we deduce that for every $r\ge3$, the maximum number of edges in an $n$-vertex $r$-graph of zero uniform Tur\'an density equals the number of edges in the iterated balanced complete $r$-partite $r$-graph on $n$ vertices.
\end{abstract}
\noindent{\small\textit{Keywords.} Ordered rainbow triangles, hypergraph Ramsey numbers, uniform Tur\'an density.\par}
\noindent{\small\textit{2020 Mathematics Subject Classification.} Primary 05C35, secondary 05D10.\par}

\section{Introduction}

\subsection{Erd\H{o}s--Hajnal conjecture and main results}

Let $\chi$ be a colouring of the pairs of $[n]=\{1,\ldots,n\}$ with colours $\I,\II,\III$. Writing $ij$ for $\{i,j\}$ and $ijk$ for $\{i,j,k\}$, we call a triple $i<j<k$ \emph{good} if $\chi(ij)=\I$, $\chi(jk)=\II$ and $\chi(ik)=\III$. In 1972, Erd\H{o}s and Hajnal~\cite{EH} introduced the problem of determining the maximum number $F(n)$ of such ordered rainbow triangles in connection with hypergraph Ramsey numbers. A colouring attaining $F(n)$ is called \emph{extremal}.

A recursive construction gives a lower bound on $F(n)$. For $n\ge3$, split $[n]$ into three consecutive intervals $V_1<V_2<V_3$ of sizes $a,b,c$ differing by at most one, where $V_i<V_j$ means that every vertex of $V_i$ precedes every vertex of $V_j$. Colour all pairs between $V_1$ and $V_2$ with $\I$, those between $V_2$ and $V_3$ with $\II$, and those between $V_1$ and $V_3$ with $\III$, then repeat within each interval of size at least three and colour all remaining pairs arbitrarily. Call a triple with one vertex in each interval a \emph{transversal}. Every transversal is good, whereas a triple meeting exactly two intervals has two pairs of the same colour and is not good. The good triples therefore form the iterated balanced complete tripartite $3$-uniform hypergraph, whose edge count $g(n)$ satisfies
\[
 g(1)=g(2)=0,\qquad g(n)=abc+g(a)+g(b)+g(c)\quad(n\ge3).
\]
Erd\H{o}s and Hajnal conjectured that this lower bound is sharp.

\begin{conjecture}[{Erd\H{o}s and Hajnal~\cite[Conjecture~II]{EH}}]
Every three-colouring of the pairs of $[n]$ has at most $g(n)$ good triples.
\end{conjecture}

The conjecture also appears in~\cite[p.~20, (22)]{E90}, \cite[Conjecture~5.2]{CFS} and~\cite[Conjecture~1.4]{MR}. Writing $T(n)$ for the maximum number of cyclic triangles in an $n$-vertex tournament, Conlon, Fox and Sudakov~\cite{CFS} proved that $g(n)\le F(n)\le T(n)$, with $T(n)=g(n)$ whenever $n$ is a power of three~\cite[Proposition~5.3]{CFS} and $T(n)=g(n)+O(n\log n)$ in general~\cite[proof of Proposition~5.5]{CFS}. Ascoli, He and Yu~\cite[Proposition~2.9]{AHY} later determined all orders with $T(n)=g(n)$, namely powers of three and integers of the form $3^a\pm 3^b$ with $a>b\ge 0$; in particular, $g(5)=4<5=T(5)$, so the tournament bound is already insufficient at $n=5$. For every $r\ge4$, Mubayi and Razborov~\cite[Theorem~2.1]{MR} proved the analogue of the conjecture for ordered rainbow $r$-cliques, and more generally for any fixed rainbow tournament on $r$ vertices. Our first theorem proves the conjecture.

\begin{theorem}\label{thm:main}
For every positive integer $n$, we have $F(n)=g(n)$.
\end{theorem}

For small $n$, extremal colourings need not admit a balanced first split. The four triples $123,125,145,345$ from~\cite[Fig.~1.1]{RRS} can all be good, since their prescriptions agree on every repeated pair. By Theorem~\ref{thm:main} they attain the maximum $g(5)=4$. These four triples have no common vertex. In a balanced first split with the prescribed cross colours, the parts have sizes $2,2,1$, so every good triple is a transversal and contains the singleton. Our second theorem shows that the balanced first split is forced for all sufficiently large orders.

\begin{theorem}\label{thm:structure}
If $n\ge449$, every extremal colouring admits a partition into consecutive intervals $V_1<V_2<V_3$ whose sizes differ by at most one, with all cross pairs coloured as in the construction. The colouring within each interval is extremal.
\end{theorem}

Erd\H{o}s and Hajnal~\cite{EH} also asked whether merging colours $\I,\II$ into red and renaming $\III$ blue changes the maximum $F(n)$. Denote by $F_2(n)$ the maximum number of triples $i<j<k$ with short pairs $ij,jk$ red and long pair $ik$ blue. For instance, $123$ and $234$ may now both count, although they require different colours on $23$ in the original problem. Conlon, Fox and Sudakov~\cite[Proposition~5.6]{CFS} proved $F_2(n)=T(n)$ and noted that $F(n)<F_2(n)$ for $n=5,7$. Together with Theorem~\ref{thm:main}, the characterisation of Ascoli, He and Yu~\cite[Proposition~2.9]{AHY} therefore determines all $n$ for which $F(n)=F_2(n)$.
Allowing instead all six rainbow patterns leads to the problem of Erd\H{o}s and S\'os~\cite{EH} of maximising the number of triples whose three pairs receive distinct colours. For all sufficiently large $n$, Balogh et al.~\cite[Theorem~4]{BHL} proved that this maximum is given by a four-part recursion. For related inducibility problems for graphs and rainbow graphs, see~\cite{PG,CMM}.

\subsection{Applications}\label{sub:app}

Our results have applications to hypergraph Ramsey numbers and uniform Tur\'an density. Throughout, we call an $r$-uniform hypergraph an $r$-graph.

\head{Hypergraph Ramsey numbers}
Erd\H{o}s and Hajnal originally introduced the ordered rainbow triangle problem in~\cite{EH} to study the following Ramsey problem. 
Let $r_3(s,e;t)$ be the least $N$ such that every $N$-vertex $3$-graph contains either $s$ vertices spanning at least $e$ edges or an independent set of size $t$. For each fixed $s\ge4$, they proved that $r_3(s,g(s);t)$ is polynomially bounded in $t$~\cite[Theorem~6]{EH}, and conjectured that increasing $e$ by one gives $r_3(s,g(s)+1;t)\ge 2^{\Omega(t)}$~\cite[Conjecture~I]{EH}. Mubayi and Razborov~\cite[proof of Theorem~1.5]{MR} established the analogous exponential bound for $r$-graphs with $r\ge4$, while for $3$-graphs Ascoli, He and Yu~\cite[Theorem~1.3]{AHY} located the transition by proving the lower bound $2^{\Omega(t^{2/3})}$. For weaker formulations in which the independence number is bounded by a power of $\log N$, see~\cite{E90,Chung,MS}.

In the random three-colouring of the pairs of $[N]$ considered by Erd\H{o}s and Hajnal~\cite[Theorem~8]{EH}, taking the good triples as edges gives independence number $O(\log N)$ with high probability, while every $s$-set spans at most $F(s)$ edges. Theorem~\ref{thm:main} therefore gives the local bound $g(s)$ simultaneously for all $s$ and yields the conjectured exponential lower bound, also stated in~\cite[Conjecture~6.1]{AHY}.

\begin{corollary}\label{cor:ramsey}
For every sufficiently large $N$ there is an $N$-vertex $3$-graph with independence number $O(\log N)$ in which every $s$-set spans at most $g(s)$ edges, simultaneously for all $1\le s\le N$. In particular, for every fixed $s\ge4$ we have $r_3(s,g(s)+1;t)\ge 2^{\Omega(t)}$.
\end{corollary}

We remark that for individual values of $s$, the Ramsey number can grow faster. For instance, Erd\H{o}s and Hajnal~\cite[Theorem~3]{EH} and Fox and He~\cite[Theorem~1.1]{FH} together give $r_3(4,3;t)=2^{\Theta(t\log t)}$. For related results on the Ramsey numbers of individual $3$-graphs, see~\cite{CFGH,GHL,Hajebi}.

\head{Uniform Tur\'an density}
Following Conlon et al.~\cite[Section~2.1]{CFGH7}, call a $3$-graph \emph{$123$-inducible} if its vertices admit an order and a pair colouring in which every edge is good; Theorem~\ref{thm:main} immediately bounds the number of edges in every $s$-vertex $123$-inducible $3$-graph by $g(s)$. In such a colouring, the colour of each pair determines its positions in every edge containing it. As Fox and He~\cite[Section~6]{FH} observed, this condition also arises in the study of uniform density, initiated by Erd\H{o}s and S\'os~\cite{ES82}. For an $r$-graph $H$ with at least one edge, let $\pi_1(H)$ be the supremum of all $d\in[0,1]$ such that for every $\eta>0$ there are arbitrarily large $H$-free $r$-graphs $G$ in which every subset $U\subseteq V(G)$ satisfies
\[
 e(G[U])\ge d\binom{|U|}{r}-\eta |V(G)|^r,
\]
and set $\pi_1(H)=0$ if $H$ has no edges.
Reiher, R\"odl and Schacht~\cite{RRS} showed that the $3$-graphs of zero uniform Tur\'an density are precisely the $123$-inducible $3$-graphs. This gives the case $r=3$ from our theorems. For $r\ge4$ the bound follows from Li and Liu~\cite{LL} and Mubayi and Razborov~\cite{MR}. 
For more on uniform Tur\'an density, see~\cite{ReiherSurvey,Lam,KKLT,KKLLSW,Bucic}.

Write $g_r(n)$ for the number of edges obtained by splitting into $r$ parts as equal as possible, taking all transversals and iterating within each part of size at least $r$. We take $g_r(n)=0$ for $n<r$. Thus $g_3=g$.

\begin{corollary}\label{cor:turan}
For every $r\ge3$ and $n\ge1$, the maximum number of edges in an $n$-vertex $r$-graph $H$ with $\pi_1(H)=0$ is $g_r(n)$. For $r=3$ and $n\ge449$, every maximiser admits a partition into three parts differing in size by at most one such that all transversals are edges and no edge meets exactly two parts.
\end{corollary}

\subsection{Outline of the proof}

In the tournament encoding of Conlon, Fox and Sudakov, each pair prescribes a position, or \emph{role}, for each endpoint in any good triple containing it. A cyclic triangle is good precisely when the two roles at each vertex agree; the other cyclic triangles are bad. The loss identity in Section~\ref{sec:prelim} bounds both the number of bad triangles and the sum of squared outdegree deviations from the mean by $O(n\log n)$ in an extremal colouring, and reduces our main theorems to an exclusion of small orders (Lemma~\ref{local:exclude}) and a structural partition result (Lemma~\ref{lem:split}). We deduce Theorems~\ref{thm:main} and~\ref{thm:structure} in Section~\ref{sec:proofs} and prove the applications in Section~\ref{sec:uniform}; the bulk of the paper (Section~\ref{sec:split}) is devoted to proving Lemma~\ref{lem:split}.

To partition the vertices we need a principal role at each vertex. In the setting of Mubayi and Razborov~\cite{MR}, a rainbow tournament on $r$ vertices gives $r$ possible roles. At a vertex, the frequency of a role is the proportion of incident pairs assigning it that role. For $r\geq 4$, they bound the second largest role frequency at a typical vertex of an extremal limit by the smaller root of
\[
 z^{r-1}+(1-z)^{r-1}=\frac{(r-1)^{r-1}}{r^{r-1}-1}.
\]
For $r=3$ the equation becomes $z^2+(1-z)^2=1/2$. Its double root leaves open an even split between two roles. In Section~\ref{sec:major} we rule this out by comparing triangles that share a pair.  For $n\ge449$, if no role at a vertex $v$ of an extremal colouring has frequency above $0.6105$, the lower bound on the good degree of $v$ forces two dense bipartite graphs in its link. Directed paths of length two using edges of these graphs can require incompatible roles on their common closing arc, forcing at least one of the resulting cyclic triangles to be bad. Counting these conflicts shows that for $n\ge449$ each vertex has a role occurring on more than $61.05\%$ of its incident pairs (Lemma~\ref{lem:major}).

Common neighbourhoods and cuts inside the three resulting role classes control their sizes and the number of wrong cross pairs (Sections~\ref{sec:rect} and~\ref{sec:flow}). Placing the classes in the order of their principal roles $1,2,3$ and correcting all cross pairs makes every triple meeting all three role classes good. Counting the gain separately for each wrong cross pair can count such a triple more than once. Section~\ref{sec:correct} relates this overlap to incompatible completions at the same vertex, forcing all cross pairs to be correct and hence the classes to be consecutive intervals.

Appendix~\ref{sec:minor} gives an integer version of the path count for smaller orders. Appendix~\ref{sec:local-roles} proves Lemma~\ref{local:exclude}. Of the $339$ orders considered there, $35$ are excluded outright by the tournament bound or a vertex-deletion bound. For the remaining $304$, we distribute the loss on each wrong cross pair between its endpoints. Appendix~\ref{sec:parameters} verifies the parameter conditions and the class bounds. The finite checks in Appendices~\ref{sec:minor}--\ref{sec:parameters} are carried out by computer using exact arithmetic. Throughout the proof, terminating decimals denote exact rationals.

\section{The tournament bound and the main structural reduction}\label{sec:prelim}

For $i<j$, direct $i\to j$ for colours $\I,\II$ and $j\to i$ for $\III$, as in~\cite[Section~5]{CFS}. Record the roles of the tail and head on each arc. For colours $\I,\II,\III$ these are $(1,2),(2,3),(3,1)$, respectively. In particular, roles advance by one along an arc in the cyclic order $1,2,3,1$. An \emph{incidence} at $v$ is a pair with distinguished endpoint $v$ and carries the role assigned to $v$ by that pair. In a good triple the two roles assigned to each vertex agree. For the converse, observe that on each pair the smaller vertex receives the smaller role. Agreement at all three vertices thus forces the roles to be $1,2,3$ in increasing order, so the triple is good. A cyclic triangle that is not good is called \emph{bad}. Write $K$ for the number of bad cyclic triangles and $\deg_{\mathrm{good}}(v)$ for the number of good triples containing $v$.

Write $d^+(v)$ for the outdegree (score) of $v$, $d^-(v)$ for its indegree, and $N^\pm(v)$ for the corresponding neighbourhoods. A subscript on a degree restricts its neighbours to the indicated set. Put
\[
 P(n)=\frac{n^3-n}{24},\qquad
 \delta_v=d^+(v)-(n-1)/2 .
\]
The extremal count for cyclic triangles goes back to Kendall and Babington Smith~\cite{KBS} and Szele~\cite{Szele} (see also~\cite{Moon,GKLV}). We use it with the contribution of the bad triangles separated.

\begin{lemma}[Tournament bound]\label{lem:scores}
The two-colour maximum $F_2(n)$ equals $T(n)$, which is $P(n)$ for odd $n$ and $P(n)-n/8$ for even $n$. For a three-colouring with $f$ good triples, $P(n)-f=K+\tfrac12\sum_v\delta_v^2$.
\end{lemma}
\begin{proof}
Each transitive triangle has a unique source. Hence the number of cyclic triangles is
\[
 \binom n3-\sum_v\binom{d^+(v)}2=P(n)-\tfrac12\sum_v\delta_v^2,
\]
where we used $\sum_v\delta_v=0$. In the three-colour problem each cyclic triangle is either good or bad, so
\begin{equation}\label{eq:energy}
 P(n)-\#\{\text{good triples}\}=K+\tfrac12\sum_v\delta_v^2.
\end{equation}
The deviations are integers for odd $n$ and half-integers for even $n$. This gives the stated upper bounds for $T(n)$. In the two-colour problem, orienting red pairs forwards and blue pairs backwards makes every counted triple cyclic, giving $F_2(n)\le T(n)$.

To attain both bounds, use the colouring of Conlon, Fox and Sudakov~\cite[Proposition~5.6]{CFS}. Direct $i<j$ forwards if $j-i$ is odd and backwards otherwise, colouring these pairs red and blue, respectively. The outdegree of $i$ is $\lfloor(i-1)/2\rfloor+\lceil(n-i)/2\rceil$, as close to $(n-1)/2$ as possible. For $i<j<k$ a cyclic triangle requires $j-i$ and $k-j$ to have the same parity and $k-i$ to have the opposite parity. As $k-i$ is their sum, both short gaps are odd and the long gap is even. Hence every cyclic triangle counts towards $F_2(n)$.
\end{proof}

The recurrence of Erd\H{o}s and Hajnal~\cite{EH}, with the omitted term $g(b)$ restored, maximises $abc+g(a)+g(b)+g(c)$ over positive integers $a,b,c$ with $a+b+c=n$. The next lemma shows that a balanced split attains this maximum.

\begin{lemma}[{Mubayi and Razborov~\cite[Lemma~4.2]{MR}}]\label{lem:balanced}
If $n_1,\ldots,n_r$ are positive integers with sum $n$ and $r\ge3$, then $\prod_{i=1}^r n_i+\sum_{i=1}^r g_r(n_i)\le g_r(n)$.
\end{lemma}

\begin{lemma}\label{lem:rec}
For $n\ge2$ we have $0\le P(n)-g(n)\le n\lceil\log_3 n\rceil/8$.
\end{lemma}
\begin{proof}
At a split into parts of sizes $a,b,c$ with $a+b+c=n$, the loss is
\[
 P(n)-abc-P(a)-P(b)-P(c)
 =\tfrac18\big(a(b-c)^2+b(c-a)^2+c(a-b)^2\big).
\]
Summing over the recursion tree makes the internal $P$-terms cancel. At a balanced split the displayed loss is at most $n/8$, and a leaf of size two contributes $P(2)=2/8$. At depth $j$ all parts have size at most $\lceil n/3^j\rceil$, so at most $\lceil\log_3 n\rceil$ levels contribute. The total size at each level is at most $n$, giving the claim.
\end{proof}

\begin{lemma}\label{lem:small}
We have $F(n)=g(n)$ for $1\le n\le9$.
\end{lemma}
\begin{proof}
Comparing $g(n)$ with $T(n)$ using Lemma~\ref{lem:scores} settles all cases except $n=5,7$, where $T(n)=g(n)+1$. A counterexample at either order would attain $T(n)$ with good triples alone. By~\eqref{eq:energy} the tournament would be regular and every cyclic triangle would be good.

Write $n=2m+1$. Every arc $u\to v$ belongs to a cyclic triangle, since otherwise $u$ beats all $m$ outneighbours of $v$ as well as $v$. Fix $v$. Its outneighbours have total score $m^2$. Subtracting their internal arcs counts the arcs from $N^+(v)$ to $N^-(v)$, so $v$ lies in $m^2-\binom m2=m(m+1)/2$ cyclic triangles.

For each role $i$ let $a_i,b_i$ count outgoing and incoming incidences with that role at $v$. Since every arc lies in a good cyclic triangle, every role occurring on an outgoing incidence at $v$ also occurs on an incoming one, and conversely. If this common support has size at least two, each vector has nonnegative integer entries of sum $m$ with largest entry at most $m-1$. Its squared norm is therefore at most $(m-1)^2+1$. Each good triple through $v$ uses an outgoing and an incoming incidence of the same role at $v$. Counting these choices and applying Cauchy--Schwarz gives
\[
 m(m+1)/2\le \sum_i a_i b_i\le (m-1)^2+1,
\]
which fails for $m=2,3$. Thus each vertex has just one role. Every pair prescribes distinct roles to its endpoints, forcing $n\le3$, a contradiction.
\end{proof}

\head{Two degree bounds}
For $n\ge2$, deleting $v$ from an extremal colouring leaves $F(n)-\deg_{\mathrm{good}}(v)\le F(n-1)$ good triples. Conversely, in an extremal colouring on $n-1$ vertices choose a vertex of maximum good degree, at least $3F(n-1)/(n-1)$. Insert a copy next to it, copy all colours to the remaining vertices and colour the pair of copies arbitrarily. Each good triple containing the chosen vertex gives a new good triple when that vertex is replaced by its copy. No good triple contains both copies. Since $F(n-1)\ge g(n-1)$, these two operations give
\begin{equation}\label{eq:degree}
 \deg_{\mathrm{good}}(v)\ge F(n)-F(n-1)\ge 3g(n-1)/(n-1).
\end{equation}
If $n$ is the least counterexample to Theorem~\ref{thm:main}, then $F(n)\ge g(n)+1$ and $F(n-1)=g(n-1)$. The deletion bound then gives $\deg_{\mathrm{good}}(v)\ge g(n)+1-g(n-1)$. Direct evaluation of the recursion gives $8(g(n)+1-g(n-1))-(n-1)^2\ge7$ for $10\le n\le448$.

\head{The two ranges}
In the \emph{large range} $n\ge449$ we assume only extremality, so~\eqref{eq:energy} gives a loss of at most $P(n)-g(n)$. At a least counterexample the loss is at most $P(n)-g(n)-1$. This improvement allows the same argument to cover a further set $\calS$ of orders below $449$, the \emph{finite range}.

Let $\calS$ consist of the integers $300\le n\le448$ satisfying
\[
 P(n)-g(n)-1\le0.00119 n^2,\qquad T(n)\ge g(n)+2,
\]
excluding the following twenty values
\[
 \begin{gathered}
 303,305,307,309,313,317,319,329,331,335,\\
 339,341,343,349,353,357,359,363,385,389.
 \end{gathered}
\]
The recursion for $g$ and Lemma~\ref{lem:scores} give $|\calS|=100$. For the $339$ orders in $[10,448]\setminus\mathcal{S}$, a local count in Appendix~\ref{sec:local-roles} rules out a least counterexample.

\begin{lemma}\label{local:exclude}
No $n\in[10,448]\setminus\calS$ is a least counterexample to Theorem~\ref{thm:main}.
\end{lemma}

In the two ranges above we prove the following structural result in Section~\ref{sec:split}.

\begin{lemma}\label{lem:split}
Let $\chi$ be an extremal colouring on $[n]$. Suppose either that $n\ge449$, or that $n\in\calS$ and $n$ is the least counterexample to Theorem~\ref{thm:main}. Then $[n]$ admits a partition into three consecutive intervals, each of size at least $0.308n$, with all cross pairs coloured as in the recursive construction.
\end{lemma}

\section{Proofs of the main theorems}\label{sec:proofs}
In the partition from Lemma~\ref{lem:split}, all transversals are good. Any triple meeting exactly two intervals has two pairs of the same colour. Thus every other good triple is internal to an interval.

\begin{proof}[Proof of Theorem~\ref{thm:main}]
The construction gives $F(n)\ge g(n)$. Suppose that $n$ is the least order with $F(n)>g(n)$. Lemma~\ref{lem:small} excludes $n\le9$, and Lemma~\ref{local:exclude} excludes $n\in[10,448]\setminus\calS$. Thus $n\ge449$ or $n\in\calS$. Take an extremal colouring and let $a,b,c$ be the sizes of the intervals given by Lemma~\ref{lem:split}. All three sizes are smaller than $n$, so minimality and Lemma~\ref{lem:balanced} give
\[
 F(n)\le abc+F(a)+F(b)+F(c)=abc+g(a)+g(b)+g(c)\le g(n),
\]
a contradiction.
\end{proof}

\begin{proof}[Proof of Theorem~\ref{thm:structure}]
Let $n\ge449$ and fix an extremal colouring. Recolouring inside any one of the intervals of Lemma~\ref{lem:split} leaves the status of all triples meeting more than one interval unchanged. Hence the colouring within each interval is extremal. List the interval sizes as $a\ge b\ge c$. Counting good triples gives $abc+F(a)+F(b)+F(c)=F(n)$, so by Theorem~\ref{thm:main},
\[
 abc+g(a)+g(b)+g(c)=g(n).
\]
By Lemma~\ref{lem:balanced} the left side cannot increase if we move a vertex from the largest part to the smallest.

To estimate the effect of such a move, put $g(0)=0$ and $h(t)=g(t+1)-g(t)$. The recursion gives
\[
 h(3u)=u^2+h(u),\quad h(3u+1)=u(u+1)+h(u),\quad h(3u+2)=(u+1)^2+h(u).
\]
For $\Delta h(t)=h(t)-h(t-1)$, $t\ge1$, these identities give $\Delta h(3u)=\Delta h(u)$ for $u\ge1$, $\Delta h(3u+1)=u$ and $\Delta h(3u+2)=u+1$. Thus $\Delta h(t)\le\lceil t/3\rceil$ by induction.

Suppose $a-c\ge2$. Summing for $c<t\le a-1$ gives $h(a-1)-h(c)\le(a-c-1)\lceil(a-1)/3\rceil$. Since $b,c\ge0.308n$, we have $a\le0.384n$ and $\lceil(a-1)/3\rceil\le0.128n+1<b$. The gain in $abc+g(a)+g(b)+g(c)$ would therefore be
\[
 (a-c-1)b-h(a-1)+h(c)\ge(a-c-1)\bigl(b-\lceil(a-1)/3\rceil\bigr)>0.
\]
This contradicts maximality, so $a-c\le1$.
\end{proof}

\section{Ramsey numbers and uniform Tur\'an density}\label{sec:uniform}

\begin{proof}[Proof of Corollary~\ref{cor:ramsey}]
Use the construction of Erd\H{o}s and Hajnal~\cite[Theorem~8]{EH}. Colour the pairs of $[N]$ independently and uniformly with the three colours. Colour each good triple red and every other triple blue. Every subset inherits the order and the pair colours, so Theorem~\ref{thm:main} gives at most $g(s)$ red triples on every $s$-set, simultaneously for all $s$.

In a fixed $t$-set, $t\ge3$, take three disjoint sets of size $m=\lfloor t/3\rfloor$ and index each by $\mathbb Z/m\mathbb Z$. Consider the $m^2$ triples with indices $(i,j,i+j)$, one vertex from each set. Any two indices determine the third, so distinct triples share no pair. Their colours are therefore independent, and each is red with probability $1/27$ regardless of the order of its vertices. A union bound gives
\[
 \Pr(\text{some $t$-set is entirely blue})\le N^t(26/27)^{m^2}.
\]
For $N\le 2^{t/1000}$ this tends to zero as $t\to\infty$, since $(\log 2)/1000<\log(27/26)/9$. Taking $t=\lceil1000\log_2 N\rceil$ gives a red $3$-graph of independence number less than $t$ for every sufficiently large $N$. Taking $N=\lfloor 2^{t/1000}\rfloor$ gives $r_3(s,g(s)+1;t)>N$ for each fixed $s\ge4$ and all sufficiently large $t$.
\end{proof}

\head{Zero uniform Tur\'an density}
Fix $r\ge3$ and put $q=\binom r2$. A pair is \emph{covered} if it lies in an edge. In an edge $x_1<\cdots<x_r$ the \emph{positions} of $\{x_i,x_j\}$ are $\{i,j\}$. In the preceding construction the colour of each covered pair determines its positions in every red triple containing it. The following characterisation extends this condition to all $r$. We use the result of Li and Liu~\cite{LL} at level $j=1$, where the $r$-cliques of a $1$-graph with singleton edges $\{u\}$ for $u\in U$ are exactly the $r$-subsets of $U$. Thus their level-1 density is precisely the uniform density defined in Section~\ref{sub:app}. If $H$ has no edges, the position condition below is vacuous and $\pi_1(H)=0$ by our convention.

\begin{theorem}[{Reiher, R\"odl and Schacht~\cite[Theorem~1.2 and Corollary~1.4]{RRS}, Li and Liu~\cite[Theorem~1.1]{LL}}]\label{thm:zero}
An $r$-graph $H$ satisfies $\pi_1(H)=0$ if and only if its vertices admit an order in which each covered pair has the same positions in all edges containing it. If there is no such order, then $\pi_1(H)\ge q^{-q}$.
\end{theorem}

A linear $r$-graph, in which any two edges meet in at most one vertex, satisfies the position condition in every order~\cite{KNRS}. The bound $q^{-q}$ is sharp~\cite{GKL,Lam2}. For triples, see also Lamaison~\cite[Theorem~1.1]{Lam} for a characterisation of $\pi_1$ in terms of allowed patterns of pair colours.

For $r\ge4$ we use the transitive case of the rainbow tournament theorem. Orient all pairs forwards in both the pattern and the host. An isomorphism of transitive tournaments preserves the vertex order, so each copy is counted once.

\begin{theorem}[{Mubayi and Razborov~\cite[Theorem~2.1 and Lemma~4.2]{MR}}]\label{thm:MR}
Let $r\geq 4$ and let $\chi:\binom{[n]}{2}\to\binom{[r]}{2}$ be a colouring. At most $g_r(n)$ ordered $r$-sets $x_1<\cdots<x_r$ satisfy $\chi(x_ix_j)=\{i,j\}$ for all $1\le i<j\le r$.
\end{theorem}

\begin{proof}[Proof of Corollary~\ref{cor:turan}]
In the recursive construction, order the parts consecutively at every split. Every edge containing a given pair is a transversal at the first split separating its endpoints. The two parts containing the endpoints thus determine the positions of the pair in every such edge. Theorem~\ref{thm:zero} gives zero uniform Tur\'an density.

Conversely, given $H$ with $\pi_1(H)=0$, take an order as in Theorem~\ref{thm:zero} and colour each covered pair by its positions. Give uncovered pairs arbitrary colours from $\binom{[r]}2$. For $r\ge4$ every edge satisfies the pattern in Theorem~\ref{thm:MR}, giving the required bound. For $r=3$, identify $\{1,2\},\{2,3\},\{1,3\}$ with $\I,\II,\III$, respectively. All edges are good, so Theorem~\ref{thm:main} gives the bound. At equality the good triples are exactly the edges of $H$. For $n\ge449$, Theorem~\ref{thm:structure} now gives the required partition.
\end{proof}

Thus $e(H)>g_r(n)$ forces $\pi_1(H)\ge q^{-q}$. For example, the four triples $123,125,145,345$ from the introduction form a tight $5$-cycle in cyclic order $3,2,1,5,4$ with the edge $234$ deleted. This $3$-graph has uniform Tur\'an density zero and ordinary Tur\'an density $1/4$~\cite[Theorem~4]{LMP}, \cite[Theorem~1.1]{BLLP}. Restoring $234$ gives five edges, exceeding $g(5)=4$. The full cycle has uniform Tur\'an density $4/27$~\cite[Theorem~1.1]{BCKMM}.

\section{Proof of Lemma~\ref{lem:split}}\label{sec:split}

In this section, we prove  Lemma~\ref{lem:split}. Section~\ref{sec:major} and Appendix~\ref{sec:minor} establish a principal role at each vertex, Sections~\ref{sec:rect} and~\ref{sec:flow} control the sizes of the resulting role classes and the wrong cross pairs, and Section~\ref{sec:correct} eliminates all wrong cross pairs.

\subsection{A principal role at each vertex}\label{sec:major}

A role is \emph{principal} at $v$ if it occurs on more than half the pairs incident with $v$; such a role is necessarily unique. We prove a stronger bound for $n\ge449$ by counting pairs of directed paths with a common closing arc that require incompatible roles on that arc. Appendix~\ref{sec:minor} uses the same count with integer bounds at smaller orders.

Write $m=(n-1)/2$ and $z_+=\max\{z,0\}$. Recall that $\delta_v=d^+(v)-m$.
Fix a vertex $v$. Put $A=N^+(v)$ and $B'=N^-(v)$, and partition these sets into $A_i,B_i$ according to the role $i$ at $v$ on the corresponding pair. The \emph{link} of $v$ is the graph on $[n]\setminus\{v\}$ whose edges are the pairs completing a good triple with $v$. Each link pair goes from $A_i$ to $B_i$ for some $i$, since the triple is cyclic and the two roles at $v$ agree. Write $G_i$ for the resulting bipartite graph on $A_i,B_i$ and $|G_i|$ for its number of edges. In the next lemma all counts are unscaled.

\begin{figure}[htbp]
\noindent\begin{minipage}[c]{0.50\linewidth}
\setlength{\unitlength}{1pt}
\small
\begin{picture}(220,111)
\put(33,55){\circle*{3.4}}
\put(111,94){\circle*{3.4}}
\put(111,16){\circle*{3.4}}
\put(189,55){\circle*{3.4}}
\put(37,57){\vector(2,1){70}}
\put(115,92){\vector(2,-1){70}}
\put(37,53){\vector(2,-1){70}}
\put(115,18){\vector(2,1){70}}
\put(184,55){\vector(-1,0){146}}
\put(26,55){\makebox(0,0)[r]{$a$}}
\put(196,55){\makebox(0,0)[l]{$b$}}
\put(111,104){\makebox(0,0){$u\in S\subseteq A_1$}}
\put(111,5){\makebox(0,0){$w\in B_2$}}
\put(159,84){\makebox(0,0){$(2,3)$}}
\put(62,25){\makebox(0,0){$(3,1)$}}
\put(111,65){\makebox(0,0){$(3,1)$}}
\put(111,44){\makebox(0,0){$(2,3)$}}
\end{picture}
\end{minipage}\hfill
\begin{minipage}[c]{0.48\linewidth}
\small
\caption{The conflict on $b\to a$. The conditions $ub\in G_1$ and $aw\in G_2$ fix the roles on $u\to b$ and $a\to w$, respectively. For the upper cycle to be good, $b\to a$ must have roles $(3,1)$. The lower cycle requires $(2,3)$.}\label{fig:paths}
\end{minipage}
\end{figure}
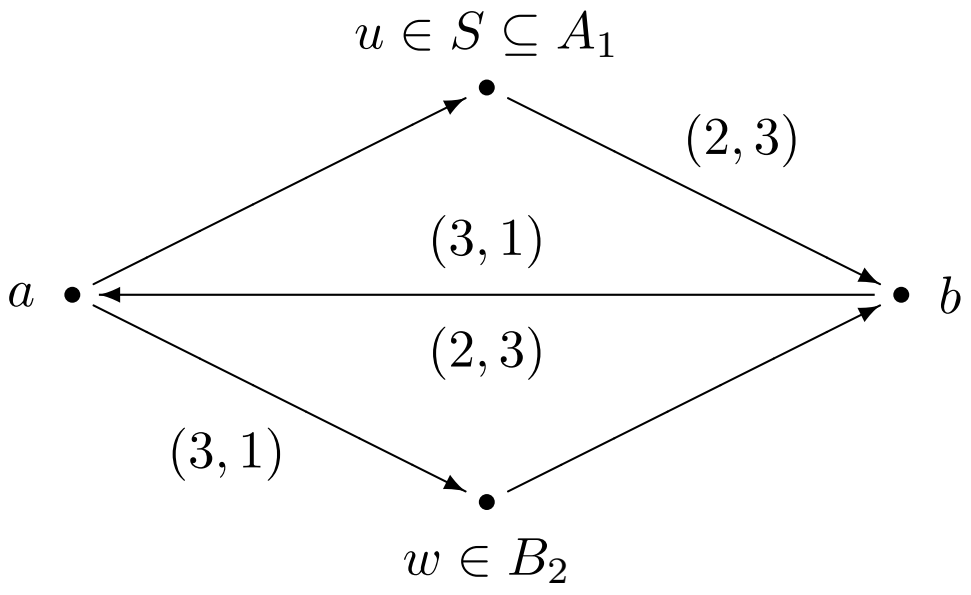

\begin{lemma}[Conflicting paths]\label{lem:paths}
Let $S\subseteq A_1$. For $a\in A_2$ and a positive integer $k$ let $N_k(a)$ consist of those $b\in B_1$ reached by at least $k$ paths $a\to u\to b$ with $u\in S$ and $ub\in G_1$. Put $H_k(a)=\{b\in B_1:d^+_{B_2}(b)>\deg_{G_2}(a)-k\}$.
One can assign disjoint families of bad triangles to the pairs $(a,b)\in A_2\times B_1$ so that each assigned triangle contains both vertices and, for each $a,k$, the pairs $(a,b)$ with $b\notin H_k(a)$ receive in total at least $k\bigl(|N_k(a)|-|H_k(a)|\bigr)-(k-1)d^+_{B_1}(a)$ triangles.
\end{lemma}
\begin{proof}
For $(a,b)\in A_2\times B_1$ with $a\to b$, assign the cyclic triangle $v\to a\to b\to v$, which is bad because $v$ has different roles on its two arcs. If $b\to a$, assign all bad triangles obtained by closing paths of either kind
\[
 a\to u\to b\quad (u\in S,\ ub\in G_1),\qquad
 a\to w\to b\quad (w\in B_2,\ aw\in G_2)
\]
with $b\to a$. Every assigned triangle has exactly one vertex in each of $A_2$ and $B_1$, so no triangle is assigned twice.

Fix $a,k$ and take $b\in N_k(a)\setminus H_k(a)$. By definition there are at least $k$ paths of the first kind. Since $b$ beats at most $\deg_{G_2}(a)-k$ vertices of $B_2$, at least $k$ neighbours of $a$ in $G_2$ beat $b$, giving at least $k$ paths of the second kind. The roles on $ub$ and $aw$ are $(2,3)$ and $(3,1)$, respectively. Thus a good cyclic triangle of the first kind requires role $1$ at $a$ on $ba$, and one of the second kind requires role $3$ (Fig.~\ref{fig:paths}). If $b\to a$, at least one entire family consists of bad triangles, giving at least $k$ of them. If $a\to b$, the assigned triangle through $v$ gives one instead. There are at least $|N_k(a)|-|H_k(a)|$ choices of $b$, and at most $d^+_{B_1}(a)$ of them incur this loss of $k-1$.
\end{proof}

\begin{lemma}\label{lem:major}
Let $n\ge449$. In every extremal colouring, each vertex has a role occurring on more than $0.6105(n-1)$ of its incident pairs.
\end{lemma}
\begin{proof}
Fix an extremal colouring. We first bound the minimum good degree and the total loss. For $449\le n<4000$, direct evaluation of the recursion gives
\[
 \max_n\left(\tfrac12-\frac{3g(n-1)}{(n-1)m^2}\right)=\frac{85}{2809856},\qquad
 \max_n\frac{P(n)-g(n)}{m^2}=\frac{91}{22801},
\]
attained at $449$ and $454$, respectively. For $n\ge4000$ put $L_n=\lceil\log_3 n\rceil$. Lemma~\ref{lem:rec} bounds the two quantities by $(1+3L_n)/(2(n-1)^2)$ and $nL_n/(2(n-1)^2)$, respectively, with $L_n\le1+\log_3 n\le n/400$. Thus with $\eta=0.000031$ and $B=0.004$, equations~\eqref{eq:degree} and~\eqref{eq:energy} give, for every $v$,
\begin{equation}\label{eq:bounds}
 \deg_{\mathrm{good}}(v)\ge \frac{3g(n-1)}{n-1}\ge(1/2-\eta)m^2,
 \qquad K+\tfrac12\sum_u\delta_u^2\le P(n)-g(n)\le Bm^2 .
\end{equation}

\head{Two competing roles}
Fix $v$ and suppose that no role at $v$ occurs on more than $1.221m$ pairs. For this local counting argument, we may rotate the role labels, or reverse both the arcs and the cyclic order of the labels. These operations preserve cyclic triangles and agreement of roles, hence also the good and bad triangles. Use them to arrange that $|A_2|+|B_2|\ge |A_1|+|B_1|\ge |A_3|+|B_3|$. All neighbourhoods and scores now refer to this orientation. A reversal changes each $\delta_u$ to $-\delta_u$, so~\eqref{eq:bounds} still holds.

Set $r=\delta_v/m$, so $|r|\le\sqrt{2B}<0.09$. We scale vertex counts by $1/m$ and pair counts by $1/m^2$, keeping $d^\pm$ for ordinary degrees. Write
\[
 (x,s,e)=\frac1m\bigl(|A_1|,|A_2|,|A_3|\bigr),\qquad
 (y,t,f)=\frac1m\bigl(|B_1|,|B_2|,|B_3|\bigr)
\]
and put
\[
 X=x+e,\quad Y=y+f,\quad
 \alpha=s-(1+r)/2,\quad \beta=t-(1-r)/2,\quad p=\alpha+\beta .
\]
By assumption $s+t=1+p\le1.221$. The link has at least $(1/2-\eta)m^2$ edges by~\eqref{eq:bounds}. Since $s+t$ is the largest scaled role count and the three counts sum to $2$,
\[
 \tfrac12-\eta\le xy+st+ef
 \le \tfrac14\big((x+y)^2+(s+t)^2+(e+f)^2\big)\le(1+p)/2,
\]
so $p\ge-2\eta$. All link pairs lie in the union of $A_2\times B_2$ and $(A\setminus A_2)\times(B'\setminus B_2)$. Thus at most $M$ pairs in this union are missing from the link in scaled units, where
\[
 C=\tfrac12-\eta-st,\qquad M=XY-C=2\alpha\beta-r^2/2+\eta\le p^2/2+\eta<0.02446 .
\]
Since $M\ge0$, we have $|\alpha-\beta|\le\sqrt{p^2+2\eta}$. Thus $\alpha,\beta\ge-0.0041$, and even $\alpha,\beta\ge-0.0001$ for $p\ge0.2$. In particular $X,Y\le0.55$. As $X+Y=1-p\ge0.779$, we get $X,Y\ge0.229$ and $XY\ge0.55(X+Y-0.55)\ge0.125$. All pairs in $A_1\times B_3$ and $A_3\times B_1$ are missing because the roles at $v$ disagree, so $xf+ey\le M$. If $f>Y/2$ then $x>X/2$ by the choice of role $3$, giving $xf>XY/4>M$. Hence $f\le Y/2$, so $f\le y$ and $Xf\le xf+ey\le M$.

\head{Two paths with a common closing arc}
Put $W=2Y/5$. Let $S$ consist of the vertices of $A_1$ of degree greater than $Wm$ in $G_1$, and let $h=|S|/m$. For $a\in A_2$ put
\[
 i_a=t-\deg_{G_2}(a)/m,\qquad j_a=d^+_S(a)/m,\qquad
 D=m^{-1}\sum_{a\in A_2} i_a,\quad q=m^{-1}\sum_{a\in A_2} j_a.
\]
Here $D$ counts missing pairs in $A_2\times B_2$ and $q$ counts arcs from $A_2$ to $S$, both in scaled units. Since $M<2XY/5$, we have $f\le M/X<W$. The vertices of $A_1\setminus S$ and $A_3$ therefore contribute at most $(x-h)W+ef\le(X-h)W$ link pairs in scaled units. They miss at least $(X-h)(Y-W)$ pairs to $B'\setminus B_2$, giving $D\le M-(X-h)(Y-W)$. To control the remaining link pairs at $S$, we will bound $q$ in terms of $D$ and the number of bad triangles.

Apply Lemma~\ref{lem:paths} with this $S$. For $a\in A_2$ let $k_a m$ be the total number of bad triangles assigned to the pairs $(a,b)$ with $b\in B_1$. In particular $\sum_a k_a m\le K$.
We shall prove for each $a\in A_2$ that
\begin{equation}\label{eq:linearpaths}
 j_a\le\lambda i_a+c k_a,\qquad
 c=9/4,\qquad
 \lambda=\begin{cases}5/2 & (p\le0.2),\\5/3 & (p>0.2).\end{cases}
\end{equation}
Fix $a$ and abbreviate $i=i_a,j=j_a$. If $j=0$ or $i>j/\lambda$, the bound is immediate. Otherwise we use Lemma~\ref{lem:paths} with $k=1$, so we need a lower bound for $|N_1(a)|$ and an upper bound for $|H_1(a)|$.

Each of the $jm$ intermediates in $S$ on the upper paths in Fig.~\ref{fig:paths} supplies more than $Wm$ endpoints. Each vertex of $(B'\setminus B_2)\setminus N_1(a)$ misses all $jm$ link pairs to these intermediates. This includes every vertex of $B_3$, since no pair in $A_1\times B_3$ is a link edge. Thus $|N_1(a)|/m\ge L(j):=\max\{W,Y-M/j\}$.

Call the vertices of $H_1(a)$ high and put $H=|H_1(a)|/m$. By integrality, $b\in B_1$ is high precisely when $d^+_{B_2}(b)\ge(t-i)m$. If $K_{vb}$ counts bad triangles through $vb$, every arc from $A_2$ to $b$ contributes one to $K_{vb}$. Hence
\[
 d^+_{B'}(b)=d^-_A(b)+\delta_b-\delta_v-1
 \le Xm+K_{vb}+\delta_b-\delta_v-1.
\]
Sum over the high vertices. They send at least $H(t-i)m^2$ arcs to $B_2$ and span $\binom{Hm}2$ arcs. The triangles counted by $K_{vb}$ are distinct as $b$ varies, since a cyclic triangle through $v$ has only one inneighbour of $v$. Using $t-X+r=p$ and $2\delta_b-1\le\delta_b^2$ gives
\[
 \bigl(H^2+2(p-i)H\bigr)m^2
 \le\sum_{b\ \mathrm{high}}(2K_{vb}+2\delta_b-1)
 \le 2K+\sum_{b\ne v}\delta_b^2.
\]
Thus by~\eqref{eq:bounds},
\[
 H^2+2(p-i)H\le R:=0.008-r^2,\qquad
 H\le U(i):=\sqrt{(p-i)^2+R}-(p-i).
\]
This estimate uses the loss bound independently of the assignment of bad triangles. Applying Lemma~\ref{lem:paths} with the bounds for $|N_1(a)|$ and $|H_1(a)|$ gives $k_a\ge L(j)-U(i)$.

\head{The endpoint estimates}
To deduce~\eqref{eq:linearpaths} it suffices to show $U(i)+(j-\lambda i)/c\le L(j)$. Since $R\ge0$, the function $U$ is convex and nondecreasing. For fixed $j$ the left side is convex in $i$, so it suffices to check $i=0,j/\lambda$. Both resulting functions of $j$ are nondecreasing and convex. Set $u=M/(Y-W)<X$. Up to $u$ we have $L(j)=W$, and from $u$ to $X$ the function $L(j)=Y-M/j$ is concave. Since $j\le h\le X$, it suffices to check $j=u,X$. If $u=0$, use $W$ as a lower bound for the right limit of $L$ at zero. With $d=Y-M/X=C/X$, the required inequalities are
\begin{equation}\label{eq:four}
 \max\{U(0)+u/c,U(u/\lambda)\}\le W,\qquad
 \max\{U(0)+X/c,U(X/\lambda)\}\le d.
\end{equation}

We start with $j=u$. For $p\ge0$, $Y=(1-r)/2-p+\alpha\ge0.234+\alpha$ gives
$2\alpha(p-\alpha)-0.4pY\le0.32p^2-0.0936p\le0$ by completing the square. For $p<0$ use $2\alpha\beta\le2\eta^2$. Hence $M\le0.4p_+Y+0.000032$, so $u\le2p_+/3+0.00024$. Since $\lambda\ge5/3$ and $p\ge-2\eta$, we have $u/\lambda-p\le0.000206$. Thus
\[
 \begin{aligned}
 U(u/\lambda)&\le\sqrt{0.008}+2(u/\lambda-p)_+<0.09,\\
 U(0)+u/c&\le\sqrt{p^2+0.008}-p+(2p_+/3+0.00024)/c<0.09,
 \end{aligned}
\]
where the last bound follows by checking the convex expression at $p=-2\eta,0.221$. This proves the first estimate since $W\ge0.0916$.

At $j=X$ we first compare $U(0)+X/c$ with $d$. Using $X+Y=1-p$ gives
\[
 d-U(0)-X/c=1-\sqrt{p^2+R}-13X/9-M/X .
\]
If $\alpha<0$, then $\alpha\beta\le\eta^2$ (use $p\ge-2\eta$ if both are negative). Hence $r^2\le 2\eta+4\eta^2$, $X<0.509$ and $M<0.000032$, giving positivity directly. Otherwise $2\beta\le X$, since $2p\le0.442<(1+r)/2$. Thus
\[
 M/X\le\alpha-0.9r^2+0.00014,\qquad r^2\le4\alpha\beta+2\eta\le\alpha+2\eta.
\]
Substitute $X=(1+r)/2-\alpha$ and use $\alpha\ge r^2-2\eta$ and $\sqrt{p^2+R}\le0.221+R/0.442$ to obtain
\[
 d-U(0)-X/c\ge 1-0.221-R/0.442-13(1+r)/18+1.3r^2-0.0002>0.0023,
\]
by monotonicity up to $r=0.09$.

Finally, $U(X/\lambda)$ is the larger root of $z^2+2(p-X/\lambda)z-R=0$. Since $d>0$ and $R\ge0$, it suffices to prove $r^2+d(d+2p-2X/\lambda)\ge0.008$. By $st\le(1+p)^2/4$ we have $C\ge C_*:=\tfrac12-\eta-(1+p)^2/4$. The bounds on $\alpha$ give $X\le V$ with $V$ as below, so $d\ge C_*/V$. For fixed $r$, $C_*/V$ decreases and $C_*/V+2p$ increases in $p$ within each range. Evaluating at the right and left endpoints, respectively, gives $d\ge d_0$ and $d+2p\ge a_0/V+b_0$ with
\[
 \begin{array}{c|cccc}
 &V&d_0&a_0&b_0\\ \hline
 p\le0.2&0.505+r/2&0.25&0.2499&0\\
 p>0.2&0.5001+r/2&0.233&0.1399&0.4
 \end{array}
\]
In both rows $a_0/V+b_0-2V/\lambda$ is positive and decreasing in $r$. Hence
\[
 r^2+d(d+2p-2X/\lambda)\ge r^2+d_0(a_0/V+b_0-2V/\lambda).
\]
The right side is convex in $r$ with negative derivative at $0.09$. There its values exceed $0.0116$ and $0.0086$, respectively. This proves~\eqref{eq:four} and hence~\eqref{eq:linearpaths}.

\head{Summing over the link}
Summing~\eqref{eq:linearpaths} over $A_2$ and dividing by $m$ gives $q\le\lambda D+cK/m^2$. To apply this bound, sum $d^+_{B'}(v')=1+d^-_A(v')+\delta_{v'}-\delta_v$ over $v'\in S$. The sum of $d^-_A(v')$ counts $\binom{hm}2$ arcs inside $S$, $qm^2$ arcs from $A_2$ to $S$ and at most $h(X-h)m^2$ arcs from the rest of $A$. Since $|G_2|/m^2=st-D$, adding the link pairs outside $S$ gives
\[
 C+D\le\frac{|G_1|+|G_3|}{m^2}
 \le (X-h)W+h(X-r-h/2)+h/(2m)+q+m^{-2}\sum_{v'\in S}\delta_{v'} .
\]
Using $2\delta_{v'}\le1+\delta_{v'}^2$ and $2K+\sum_{u\ne v}\delta_u^2\le Rm^2$ from~\eqref{eq:bounds} together with our estimate for $q$, we bound the last two terms by $\lambda D+cR/2+h/(2m)$. Substitute $C=XY-M$ and $D\le M-(X-h)(Y-W)$. Writing $w=X-h$, we obtain
\[
 XY-X^2/2+Xr\le\lambda M+cR/2+h/m
 +w\bigl(W-(\lambda-1)(Y-W)\bigr)+rw-w^2/2.
\]
Now $W\le(\lambda-1)(Y-W)$, $rw-w^2/2\le r^2/2$ and $h/m\le X/224$ since $m\ge224$. Thus
\[
 0\ge G:=XY-X^2/2+Xr-X/224-\lambda M-cR/2-r^2/2.
\]
At fixed $\alpha,r$, write $X=(1+r)/2-\alpha$, $Y=1-p-X$ and $\beta=p-\alpha$. On each range the derivative of $G$ in $p$ is $-X-2\lambda\alpha<0$ since $X\ge0.229$ and $\alpha\ge-0.0041$. Thus substituting the right endpoint of each range gives a lower bound for $G$. Both resulting quadratics in $(\alpha,r)$ have positive $\alpha^2$ coefficient. Completing the square gives
\[
 \begin{array}{cccc}
 \toprule
 p&\det\nabla^2G&\text{minimiser }(\alpha,r)&\text{lower bound for }G\\
 \midrule
 0.2&111/4&(5627/124320,-331/7770)&0.00385\\
 0.221&409/36&(104941/11452000,-18321/409000)&0.00009\\
 \bottomrule
 \end{array}
\]
Both lower bounds are positive, contradicting $G\le0$.
\end{proof}

\subsection{Common neighbourhoods of a wrong pair}\label{sec:rect}

The relabelling in Lemma~\ref{lem:major} was local to the chosen vertex. We return to the original order, orientation and role labels and assume the hypotheses of Lemma~\ref{lem:split}. At each vertex $v$ take its principal role, which exists by Lemma~\ref{lem:major} in the large range and by Lemma~\ref{lem:local} in the finite range. For each role, the vertices at which it is principal form a \emph{class}. A pair joining different classes is a \emph{cross pair}. An endpoint of a pair is \emph{correct} if it uses its principal role there, and \emph{wrong} otherwise. A cross pair is \emph{correct} if both endpoints are correct and \emph{wrong} otherwise.

With respect to this partition, a transversal is a triple with one vertex in each of the three role classes. These classes need not be intervals in the vertex order.

From here through the proof of Lemma~\ref{lem:split}, we divide vertex and pair counts by $n$ and $n^2$, respectively. We refer to these normalised counts as masses. Degrees $d^\pm$ remain unscaled. Put
\[
 B_0=(K+\tfrac12\sum_v\delta_v^2)/n^2,\qquad \rho_v=\delta_v/n.
\]
By~\eqref{eq:energy}, $B_0=(P(n)-F(n))/n^2$. In the large range use~\eqref{eq:bounds}, and in the finite range use $F(n)\ge g(n)+1$ and the definition of $\calS$. Together with $|\rho_v|\le\sqrt{2B_0}$ these give the first two bounds below. The principal role occurs on more than $\mu(n-1)$ pairs at each vertex. We also fix constants $\tau,d_{\max},D_{\max}$ for the estimates in this section.
\[
\begin{array}{lcccccc}
 & B_0\le & |\rho_v|\le & \mu & \tau & d_{\max} & D_{\max}\\\midrule
\text{large}&0.001&0.045&0.6105&0.110&0.023&0.00101\\
\text{finite}&0.00119&0.049&0.615&0.114&0.024&0.0012
\end{array}
\]
Call a neighbour of $v$ \emph{principal at $v$} if their pair assigns $v$ its principal role. Let $X_v$ and $Y_v$ be the sets of principal outneighbours and inneighbours of $v$, respectively. Write
\[
 x_v=|X_v|/n=d^+(v)/(2n)+\alpha_v,\qquad
 y_v=|Y_v|/n=d^-(v)/(2n)+\beta_v.
\]
We have $\alpha_v+\beta_v>(\mu-1/2)(1-1/n)>\tau$. Let $M_v$ count pairs in $X_v\times Y_v$ not making a good triple with $v$, divided by $n^2$. Every good triple at $v$ outside this rectangle uses two nonprincipal incidences. Hence
\[
 \frac{\deg_{\mathrm{good}}(v)}{n^2}+M_v
 \le x_vy_v+\bigl(d^+(v)/n-x_v\bigr)\bigl(d^-(v)/n-y_v\bigr)
 =\frac{(n-1)^2}{8n^2}-\frac{\rho_v^2}2+2\alpha_v\beta_v .
\]
By~\eqref{eq:bounds} the normalised good degree falls short of $(n-1)^2/(8n^2)$ by at most $0.000031/4$ in the large range. In the finite range, Section~\ref{sec:prelim} gives $\deg_{\mathrm{good}}(v)\ge g(n)+1-g(n-1)>(n-1)^2/8$. Thus
\begin{equation}\label{eq:miss}
 M_v\le 2\alpha_v\beta_v-\rho_v^2/2+0.000008 .
\end{equation}
It follows that $\alpha_v\beta_v\ge-0.000004$. Since $\alpha_v+\beta_v>\tau\ge0.110$, each of $\alpha_v,\beta_v$ is at least $-0.0001$.

For an arc $u\to v$ let $h_{uv}$ count bad triangles containing this arc, divided by $n$. If a cross pair is wrong at its tail but lies in few bad triangles, then most principal inneighbours of its tail must beat the head. This constrains the sizes of both principal inneighbourhoods. Under the bounds below, a wrong tail forces both $\beta$ values to be small, and a wrong head both $\alpha$ values. We use $d,h,j-h$ to bound $\max\{|\rho_u|,|\rho_v|\}$, $h_{uv}$ and $|\rho_u-\rho_v|/2$, respectively. The parameter $D$ absorbs $K/n^2$ and the error in~\eqref{eq:miss}. Appendix~\ref{sec:parameters} gives the choices for each $n,K$.

Let $0\le d\le d_{\max}$, $0\le h\le0.014$, and let $l\ge h+d$, $j\ge h$ satisfy $l\le0.03$, $0<j\le0.020$. Choose $A_0\ge0.25+d/2$ with $A_0\le0.262$, $D\ge K/n^2+0.000008$ with $D\le D_{\max}$, and $0.052\le\theta\le\tau/2$. We require
\begin{align}
 (\tau-l)(\theta-j)-(\tau+l)^2/8&>D, \label{eq:rect1}\\
 2j\big((\theta-X-l)(2\theta-X-j)-D\big)&>
 (A_0+h-\theta+X)(j^2-X^2) \quad(0\le X\le j).\label{eq:rect2}
\end{align}

\begin{lemma}\label{lem:rect}
Assume the parameter conditions above, including~\eqref{eq:rect1} and~\eqref{eq:rect2}. Let $u\to v$ be a cross pair with $|\rho_u|,|\rho_v|\le d$, $|\rho_u-\rho_v|\le 2(j-h)$ and $h_{uv}\le h$. If the tail uses a nonprincipal role then $\beta_u,\beta_v<\theta$. If the head uses a nonprincipal role then $\alpha_u,\alpha_v<\theta$.
\end{lemma}
\begin{proof}
Suppose the tail is wrong. Put $Y'=Y_u\cap N^-(v)$. Each $y\in Y_u\setminus Y'$ gives a bad cyclic triangle $y\to u\to v\to y$ because the roles at $u$ disagree. Thus $|Y'|/n\ge y_u-h$. Both $Y'$ and $Y_v$ lie in $N^-(v)$, so their intersection $P=Y_u\cap Y_v$ has mass at least $y_u-h+y_v-d^-(v)/n$. Also
\[
 |N^+(v)\cap N^-(u)|/n\le d^-(u)/n-|Y'|/n
 \le d^-(u)/(2n)-\beta_u+h.
\]
Subtracting this bound from $d^+(v)/n$ gives a lower bound on the mass of the common outneighbours. Intersect this set with $X_u$ and $X_v$ in turn to obtain $Z_u=X_u\cap N^+(v)$ and $Z_v=X_v\cap N^+(u)$. With $q=(\rho_v-\rho_u)/2$ we get
\begin{align*}
 |P|/n&\ge \beta_u+\beta_v+q-h,\\
 |Z_u|/n&\ge \alpha_u+\beta_u+\rho_v-h,\\
 |Z_v|/n&\ge \alpha_v+\beta_u+(\rho_u+\rho_v)/2-h.
\end{align*}

Compare the links on $P\times Z_w$, for $w=u,v$. If $y\in P,z\in Z_w$ make a good triple with $w$, then $z\to y$. The principal roles at $u,v$ are distinct, so the roles at $y$ on $yu,yv$ differ. Hence $y,z$ form a bad cyclic triangle with the other endpoint. For fixed $w$ these triangles are distinct, giving
\[
 |P||Z_w|/n^2\le M_w+K/n^2.
\]
For $w=u$ we can include a second rectangle. Put $Z=X_u\cap X_v$. If $y\in Y'\setminus P$ and $z\in Z$, then $v$ uses its principal role on $vz$ and another role on $yv$. Again goodness at $u$ forces a bad cyclic triangle at $v$. The rectangles $P\times Z_u$ and $(Y'\setminus P)\times Z$ have disjoint row sets in $Y_u\times X_u$. Each resulting triangle at $v$ determines its row and column by the directions of its arcs at $v$, so we count each miss at $u$ and each bad triangle at $v$ at most once. Thus
\[
 \bigl(|P||Z_u|+(|Y'|-|P|)|Z|\bigr)/n^2\le M_u+K/n^2.
\]
At most $d^+(v)-|X_v|$ vertices of $Z_u$ lie outside $Z$, so
\[
 |Z|/n\ge |Z_u|/n-d^+(v)/(2n)+\alpha_v
 \ge\alpha_u+\alpha_v+\beta_u-A_0-h .
\]

Write $t=\min(\beta_u,\beta_v)$, $s=\max(\beta_u,\beta_v)$ and $X=s-t$. Let $w_{\mathrm{lo}}$ and $w_{\mathrm{hi}}$ be the endpoints with $\beta$-values $t$ and $s$, respectively, breaking ties arbitrarily. Put $z_{\mathrm{lo}}=\alpha_{w_{\mathrm{lo}}}$ and $z_{\mathrm{hi}}=\alpha_{w_{\mathrm{hi}}}$. Suppose $s\ge\theta$. Since $q\ge h-j$ and $l\ge d+h$, we have
\[
 |P|/n\ge P_0:=s+t-j>0,\qquad |Z_w|/n\ge\alpha_w+t-l .
\]
The first rectangle bound and~\eqref{eq:miss} now give
\[
 P_0(z_{\mathrm{lo}}+t-l)\le2tz_{\mathrm{lo}}+D,\qquad P_0(z_{\mathrm{hi}}+t-l)\le2sz_{\mathrm{hi}}+D.
\]
Put $Q=(t-l)P_0-D$. Rearranging yields
\begin{equation}\label{eq:both}
 (j-X)z_{\mathrm{lo}}\ge Q,\qquad (j+X)z_{\mathrm{hi}}\ge Q.
\end{equation}
If $t\le\theta-j$, then $s-t-j\ge0$. The first inequality gives
\[
 D\ge z_{\mathrm{lo}}(s-t-j)+(t-l)(s+t-j).
\]
The coefficient of $s$ is $z_{\mathrm{lo}}+t-l>\tau-l>0$. Substituting $s=\theta$ and then $z_{\mathrm{lo}}=\tau-t$ gives
\[
 D\ge 2t^2-(\tau+l)t+(\tau-l)(\theta-j)
 \ge (\tau-l)(\theta-j)-(\tau+l)^2/8,
\]
contrary to~\eqref{eq:rect1}. Thus $t>\theta-j$. In particular $t-l>\theta-j-l>0$ and $P_0>2\theta-2j$, so~\eqref{eq:rect2} at $X=j$ gives $Q>0$.

Since $\alpha_w\le d^+(w)/(2n)$ and $\beta_w\le d^-(w)/(2n)$ for $w=u,v$, all four quantities lie in $[-0.0001,A_0]$. Hence $X\le0.2621$ and $(j-X)z_{\mathrm{lo}}\le\max\{jA_0,0.0001X\}<0.01$. If $t>\tau$, then $Q>(\tau-l)(2\tau-j)-D>0.01$, contradicting~\eqref{eq:both}. Thus $t\le\tau$, so $z_{\mathrm{lo}}>\tau-t\ge0$ and~\eqref{eq:both} forces $X<j$. In particular $s=t+X<\tau+j<0.14$.

Now define the nonnegative remainders
\[
 R_{\mathrm{lo}}=z_{\mathrm{lo}} - Q/(j-X),\qquad R_{\mathrm{hi}}=z_{\mathrm{hi}} - Q/(j+X).
\]
As $t\ge\theta-X$ and $P_0\ge2\theta-X-j$, inequality~\eqref{eq:rect2} gives
\[
 \frac{Q}{j-X}+\frac{Q}{j+X}=\frac{2jQ}{j^2-X^2}> A_0+h-t.
\]
Thus $R_{\mathrm{lo}}+R_{\mathrm{hi}}<z_{\mathrm{lo}}+z_{\mathrm{hi}}+t-A_0-h$. 
In~\eqref{eq:both} the excess over $Q$ at $u$ is $\Delta_u:=2\alpha_u\beta_u+D-P_0(\alpha_u+t-l)$.
It equals $(j-X)R_{\mathrm{lo}}$ if $u=w_{\mathrm{lo}}$ and $(j+X)R_{\mathrm{hi}}$ otherwise, so $\Delta_u\le 2j(R_{\mathrm{lo}}+R_{\mathrm{hi}})$.

Since $Z\subseteq Z_u$, the coefficient of $|P|/n$ in the combined mass of the two rectangles is $(|Z_u|-|Z|)/n\ge0$. Replacing $|P|/n$ by $P_0$ and using~\eqref{eq:miss} gives
\[
 2\alpha_u\beta_u+D\ge
 P_0\frac{|Z_u|}{n}+\left(\frac{|Y'|}{n}-P_0\right)\frac{|Z|}{n}.
\]
Now $|Z_u|/n\ge\alpha_u+t-l$ and $|Y'|/n\ge y_u-h$, with
$y_u-h-P_0\ge(n-1)/(4n)-d/2-h-s+j>2j$.
Using the lower bound on $|Z|/n$ and $\beta_u\ge t$, we obtain
\[
 \Delta_u\ge (y_u-h-P_0)(z_{\mathrm{lo}}+z_{\mathrm{hi}}+t-A_0-h)>2j(R_{\mathrm{lo}}+R_{\mathrm{hi}}),
\]
a contradiction. Reversing the arcs and the cyclic order of the roles interchanges $\alpha$ and $\beta$, proving the assertion for a wrong head.
\end{proof}

\subsection{Cuts within the role classes}\label{sec:flow}

Let $E$ be the number of wrong cross pairs divided by $n^2$. We prove the following bounds, which will be used together in Section~\ref{sec:correct}.

\begin{lemma}\label{lem:classes}
Under the hypotheses of Lemma~\ref{lem:split}, every class has mass at least $0.308$ and $E+B_0\le0.0075$.
\end{lemma}

A cross pair is \emph{reversed} if its direction is opposite to
that prescribed by the principal roles of its endpoints. When class sizes differ substantially, the score bounds force many reversals. We use Lemma~\ref{lem:rect} to restrict their endpoints and cuts inside a class to bound their number.

\head{Exceptional vertices and pairs}
Fix parameters satisfying the conditions of Lemma~\ref{lem:rect}. Set aside the vertices with $|\rho_v|>d$, calling the rest \emph{ordinary}. An arc $u\to v$ between ordinary vertices is \emph{exceptional} if $h_{uv}>h$ or $|\rho_u-\rho_v|>2(j-h)$. Let $r$ bound the mass of vertices set aside and $e$ the mass of exceptional pairs. Between any two classes, let $e_1$ bound the exceptional mass in a specified direction and $e_2$ the total exceptional mass in both directions.

Write $\int_S f=n^{-1}\sum_{v\in S}f(v)$. Let $\sigma$ bound $|\int_S\rho|$ for every set $S$ of ordinary vertices, and $V_0$ bound $\sum_{v\text{ ordinary}}\delta_v^2/2$. Appendix~\ref{sec:parameters} gives all these bounds.

Among ordinary vertices let $T=\{v:\beta_v<\theta\}$ and $U=\{v:\alpha_v<\theta\}$. They are disjoint since $\alpha_v+\beta_v>\tau\ge2\theta$. By Lemma~\ref{lem:rect} each nonexceptional wrong cross pair of ordinary vertices has either its tail wrong and both endpoints in $T$, or its head wrong and both endpoints in $U$. In particular exactly one endpoint is wrong. Such an arc is reversed, since its direction and the role at one endpoint determine the role at the other. Conversely, every reversed cross pair is wrong. Among nonexceptional cross pairs of ordinary vertices, we call a reversal \emph{of type $T$} if its tail is wrong and \emph{of type $U$} if its head is wrong. For $v\in T$ we have $\beta_v<\theta$ and $\alpha_v>\tau-\theta$, so
\[
 y_v\le(0.25+\theta)-\rho_v/2\le Y:=0.25+\theta+d/2,\qquad
 d^+(v)/n-x_v\le R:=0.25-\tau+\theta+d/2.
\]
The dual bounds hold in $U$, with $x_v$ and the nonprincipal incoming mass in place of the corresponding quantities.

\head{Naming the classes}
If necessary, reverse the vertex order and interchange colours $\I,\II$, leaving $\III$ fixed. This reverses every arc, interchanges roles $1,3$ and the sets $T,U$, and preserves goodness. We can then name the classes $A,B,C$ in the prescribed cyclic order $A\to B\to C\to A$ so that their respective masses $a,b,c$ satisfy $c\le a\le b$. We also use $A,B,C$ for the corresponding principal roles, which may be any cyclic shift of $1,2,3$. The classes may still be interlaced in the vertex order.

Let $L_{BA}$ be the mass of nonexceptional reversed pairs $B\to A$ on ordinary vertices with both ends in $T$, and $J_{BA}$ the corresponding mass in $U$. Define $L_{AC},L_{CB},J_{AC},J_{CB}$ cyclically and put $M_{BA}=L_{BA}+J_{BA}$, and similarly for the other two directions.

Let $(b_*,c_*)=(0.391,0.218)$ in the large range, $(0.388,0.220)$ in the finite range. Each vertex with principal role~$1$ or~$3$ has more than $\mu(n-1)$ principal incidences, all to its right or all to its left, respectively. Thus each of these two classes has mass at most $1-\mu(n-1)/n\le b_*$, and role~$2$ occurs. At a vertex with principal role~$2$ the principal incoming and outgoing incidences require earlier and later vertices, respectively. There are at least $0.223n$ of each, since $\alpha_v,\beta_v\ge-0.0001$, $|\rho_v|\le0.049$ and $n\ge300$. It follows that the first and last $\lceil0.223n\rceil$ vertices have principal roles $1$ and $3$, respectively. The classes of roles $1$ and $3$ thus both have mass in $[0.223,b_*]$, so the median mass $a$ is at most $b_*$. The class of role~$2$ has mass at least $1-2b_*$, whence $c\ge\min\{0.223,1-2b_*\}\ge c_*$.

\head{Counting reversals}
Write $A^\circ,B^\circ,C^\circ$ for the ordinary vertices of the three classes. Let $r_A,r_B,r_C$ be the actual masses set aside, with sum $r'$. For distinct classes $X,Y$, write $e_{XY}$ for the total exceptional mass between $X$ and $Y$ in both directions, and $e_{X\to Y}$ for the exceptional mass directed from $X$ to $Y$. To estimate the outdegree sum on $A^\circ$, count its internal arcs and initially direct all pairs to $B^\circ$ outwards and all pairs to $C^\circ$ inwards. The correction, divided by $n^2$, is $M_{AC}-M_{BA}+e_{A\to C}-e_{B\to A}$. Dropping the nonnegative $e_{A\to C}$ and any outgoing arcs to vertices set aside, and using $d^+(v)=(n-1)/2+n\rho_v$, gives
\[
 M_{BA}-M_{AC}\ge
 (a-r_A)\left(\frac{b-r_B-c+r_C}{2}-\frac{r'}2\right)
 -e_{B\to A}-\int_{A^\circ}\rho .
\]
The product differs from $a(b-c)/2$ by a loss of
$r_A(1/2-c-r_A/2)+(a-r_A)r_B\le m_0(r_A+r_B)$, where $m_0=\max(a,1/2-c)$. Thus
\begin{equation}\label{eq:low}
 M_{BA}-M_{AC}\ge G:=a(b-c)/2-m_0 r-e_1-\sigma.
\end{equation}

For upper bounds put $p_0=0.25+\theta$, $P=p_0+r$ and $F_0=e+\sigma/2$. Write $t_A=|A\cap T|/n$ and $u_B=|B\cap U|/n$, and similarly for the other classes. Count principal incoming arcs at $A\cap T$. Among pairs to $C^\circ$ we lose at most the exceptional pairs and the reversals counted by $L_{AC}$, since $T\cap U=\varnothing$. The reversals counted by $L_{BA}$ give additional principal incoming arcs. Comparing with $y_v\le p_0-\rho_v/2$ gives the first bound below. Counting principal outgoing arcs at $B\cap U$ gives the second.
\[
\begin{aligned}
 L_{BA}-L_{AC}&\le t_A(p_0-c+r_C)+e_{AC}-\tfrac12\int_{A\cap T}\rho,\\
 J_{BA}-J_{CB}&\le u_B(p_0-c+r_C)+e_{BC}+\tfrac12\int_{B\cap U}\rho .
\end{aligned}
\]
In particular,
\begin{equation}\label{eq:flow}
 L_{BA}-L_{AC}\le a(P-c)_++F_0,\qquad
 J_{BA}-J_{CB}\le b(P-c)_++F_0 .
\end{equation}
The cyclic version of the second estimate gives
\[
 J_{CB}-J_{AC}\le u_C(p_0-a+r_A)+e_{AC}+\tfrac12\int_{C\cap U}\rho .
\]
Adding this to the two estimates preceding~\eqref{eq:flow} gives $M_{BA}-M_{AC}$ on the left. The exceptional allowances sum to $2e_{AC}+e_{BC}\le2e$. Thus~\eqref{eq:low} gives
\begin{equation}\label{eq:easyflow}
 G\le(1-c)(P-c)_++c(P-a)_++2e+3\sigma/2.
\end{equation}

For a sharper comparison, retain the signs of the score corrections and use the outdegree estimate before~\eqref{eq:low}. The exceptional terms cost at most $2e_{AC}+e_{BC}+e_{B\to A}\le2e$. The score correction is the average of the integrals of $\rho$ over $A^\circ$ and over $(A^\circ\setminus T)\cup(B\cap U)\cup(C\cap U)$, hence at most $\sigma$. The remaining terms are bounded by
\[
 m_0(r-r_C)+(1-c)(p_0+r_C-c)_++c(p_0+r-r_C-a)_+ .
\]
This is convex in $r_C\in[0,r]$, so taking the larger endpoint value gives
\begin{equation}\label{eq:refined}
\begin{aligned}
 a(b-c)/2\le 2e+\sigma+\max\big\{&
 m_0 r+(1-c)(p_0-c)_++c(P-a)_+,\\
 &(1-c)(P-c)_++c(p_0-a)_+\big\}.
\end{aligned}
\end{equation}

\head{Counting cuts inside a class}
In the cut estimates, $j$ denotes a mass of reversals, distinct from the parameter in Lemma~\ref{lem:rect}. For a reversal of type $T$ from $B$ to $A$, the tail has few nonprincipal outgoing arcs. We use its set of such reversals to define a cut inside $A$. Put $k_0=1/2-b-r-R/2$ and $W_0=(K+10V_0)/n^3$.

\begin{lemma}[Cut bound]\label{lem:cut}
Put $L=L_{BA}$, $j=L_{AC}$ and $H=L-j$. Then
\[
 kH+\frac{0.95H^2}{a}+\left(k+\frac{0.9H}{a}-R/3.8\right)j\le W
\]
for both $(k,W)=(k_0-e/a,Re+W_0)$ and $(k_0,Ye+W_0)$. For $L=J_{BA}$, $j=J_{CB}$ the same bounds hold with $a,b$ exchanged throughout, including in $k_0$.
\end{lemma}
\begin{proof}
For $i\in B\cap T$, let $S_i$ consist of the neighbours of $i$ counted in $L$. Each such arc is wrong at $i$, so $s_i=|S_i|/n\le R$. Sum the number of arcs from $S_i$ to $A^\circ\setminus S_i$ over $i$ and divide by $n^3$. Denote this count by $\mathcal C$. Consider such an arc $u\to u'$. Since $i\in T$ and $T\cap U=\varnothing$, if $iu'$ is nonexceptional and wrong then it must be a reversal of type $T$, putting $u'$ in $S_i$. Thus if $iu'$ is nonexceptional, it is correct. In this case $i\to u\to u'\to i$ is a bad cyclic triangle, since both $u,u'$ use role $A$ on their pairs with $i$. Each such triangle determines $i,u,u'$ uniquely, while each exceptional pair $iu'$ allows at most $Rn$ choices of $u$. Hence $\mathcal C\le K/n^3+R e_{AB}$.

For $u\in A^\circ$ put $p(u)=|\{i:u\in S_i\}|/n$. Let $\ell(u)$ and $f(u)$ be the masses of its outneighbours counted in $L_{AC}$ and its exceptional neighbours in $C$, respectively. We have $\int_{A^\circ}p=L$ and $\int_{A^\circ}\ell=j$. Each arc counted in $L_{BA}$ or $L_{AC}$ is principal at its head and nonprincipal at its tail, with both ends in $T$. Hence $p\le Y$ and $\ell\le R$.

If $p(u)>0$, then $u\in T$ and at most $(b-p(u))n$ of its outneighbours lie in $B$. Its outneighbours in $C^\circ$ are counted by $\ell(u)$ or $f(u)$. Allowing also for all vertices set aside gives
\[
 d^+_{A^\circ}(u)/n\ge 1/2-1/(2n)-b-r+\rho_u+p(u)-\ell(u)-f(u).
\]
Sum this bound over $u\in S_i$ and then over $i$. Subtracting $\binom{ns_i}2$ internal arcs for each $i$ cancels the term $-L/(2n)$ after normalisation. Thus
\[
 \mathcal C\ge(1/2-b-r)L+\int_{A^\circ}p(\rho+p-\ell-f)
 -\tfrac12\int_{B\cap T}s_i^2 .
\]
The last integral is at most $RL$. Also $p\rho\ge-0.05p^2-5\rho^2$ and $\int_{A^\circ}\rho^2\le 2V_0/n^3$. Comparing the two estimates on $\mathcal C$ leaves
\[
 R e_{AB}+W_0\ge k_0 L+\int_{A^\circ}\bigl(0.95p^2-p(\ell+f)\bigr).
\]
Put $f_*=\int_{A^\circ}f$. Complete the square and apply Cauchy--Schwarz on a set of mass at most $a$. For the subtracted term use $(\ell+f)^2\le R\ell+(R+c)f$, since $\ell\le R$ and $\ell+f\le c$. We obtain
\[
 R e_{AB}+W_0
 \ge k_0 L + \frac{(0.95L-(j+f_*)/2)^2}{0.95a}
 -\frac{Rj+(R+c)f_*}{3.8}.
\]
Using $L=H+j$ and $f_*\le e$ gives
\[
 \frac{(0.95L-(j+f_*)/2)^2}{0.95a}
 \ge\frac{(0.95H+0.45j)^2}{0.95a}-\frac{Lf_*}{a}
 \ge\frac{0.95H^2+0.9Hj}{a}-\frac{Le}{a}.
\]
Since $c\le1/3$, $R\ge0.25-0.114+0.052$ and $e_{AB}+f_*\le e$, we have $R+c\le3.8R$. Combining $-Le/a$ with $k_0L$ gives the first bound. For the second, first use $\int_{A^\circ}pf\le Yf_*$. Completing the square with $\ell$ alone leaves $k_0$ unchanged, and $R e_{AB}+Y f_*\le Ye$. Reversing all arcs and exchanging $A,B$ interchanges the two types of reversals and gives the bounds for $J$.
\end{proof}

\begin{proof}[Proof of Lemma~\ref{lem:classes}]
Use the roles $1,2,3$ in the vertex order fixed above. Consider a nonexceptional reversal from class $2$ to class $1$ with both endpoints in $U$. Since its tail is correct, this arc has roles $(2,3)$ and hence colour $\II$, so the vertex in class $2$ comes first. It has at most $Yn$ principal outgoing incidences, so it has more than $\mu(n-1)-Yn$ principal incoming incidences from earlier vertices. The vertex in class $1$ has more than $\mu(n-1)$ later vertices. Thus the endpoints of all these reversals lie in a common interval of at most $(1+Y)n-2\mu(n-1)$ positions. The product of the two class sizes in this interval is at most a quarter of its squared length, so the mass of these reversals is at most
\[
 J_*=(1+Y-2\mu+2\mu/n)^2/4.
\]
Dually, the same bound holds for nonexceptional reversals from class $3$ to class $2$ with both endpoints in $T$.

With $c=1-a-b$ and the other parameters fixed, let $D(a,b,z)$ bound $H=L_{BA}-L_{AC}$ when $0\le j=L_{AC}\le z$. We take the minimum of the bound $a(P-c)_++F_0$ in~\eqref{eq:flow} and the following nonnegative bound from Lemma~\ref{lem:cut}. Use the first choice of $(k,W)$ for $n<1000$ and the second thereafter, with the estimates of Appendix~\ref{sec:parameters}. If $H\le0$ the bound is automatic. For fixed $H>0$ the left side in Lemma~\ref{lem:cut} is affine in $j$, so if the inequality holds anywhere in $[0,z]$ it holds at one of the endpoints. At each endpoint take the largest nonnegative root of the corresponding quadratic in $H$, or zero if there is no such root. Use the larger of these two bounds. Exchanging $a,b$ gives the bound $D(b,a,z)$ for $J_{BA}-J_{CB}$ when $J_{CB}\le z$.

Put $Z=c(P-a)_++e_2+\sigma/2$ and $Z^\prime=c(P-b)_++F_0$. Then $J_{CB}-J_{AC}\le Z$ and $L_{AC}-L_{CB}\le Z^\prime$ by the cyclic forms of~\eqref{eq:flow}, using $e_{AC}\le e_2$ in the first. To bound $G$ in~\eqref{eq:low}, write
\[
 M_{BA}-M_{AC}=(L_{BA}-L_{AC})+(J_{BA}-J_{CB})+(J_{CB}-J_{AC}).
\]
If $A$ has role~$2$, then $L_{BA},J_{AC}\le J_*$. The first difference is at most $J_*$ and the third at most $Z$, while $J_{CB}\le J_{AC}+Z\le J_*+Z$ bounds $j$ for the second. If $B$ has role~$2$, then $J_{BA},L_{CB}\le J_*$. Use $L_{AC}\le L_{CB}+Z^\prime$ in the first difference and combine the last two into $J_{BA}-J_{AC}\le J_*$. If $C$ has role~$2$, then $L_{AC},J_{CB}\le J_*$. Both applications of the cut bound have $j\le J_*$ and the last difference is at most $\min(J_*,Z)$. By~\eqref{eq:low} this gives the following upper bounds on $G$.
\[
\begin{array}{ccl}
\text{role 2}&\text{terms at most }J_*&\text{upper bound}\\\midrule
 A&L_{BA},J_{AC}&J_*+Z+D(b,a,J_*+Z)\\
 B&J_{BA},L_{CB}&J_*+D(a,b,J_*+Z^\prime)\\
 C&L_{AC},J_{CB}&D(a,b,J_*)+D(b,a,J_*)+\min(J_*,Z).
\end{array}
\]
\head{Bounding the number of wrong cross pairs}
Let $t$ denote either $|T|/n$ or $|U|/n$. For $T$, sum the first inequality immediately before~\eqref{eq:flow} and its two cyclic shifts. For $U$, do the same with the second inequality. The left-hand sides sum to zero. The coefficients of $t_A,t_B,t_C$ or $u_A,u_B,u_C$ are at most $P-c$, and the exceptional terms sum to at most $e$. By Cauchy--Schwarz the absolute score contribution is at most $\tfrac12\sqrt{t\cdot2V_0/n^3}$. Thus
\begin{equation}\label{eq:smalltu}
 (c-P)t\le e+\sqrt{V_0/(2n^3)}\sqrt t.
\end{equation}
For $c>P$ let $t_*$ be the square of the larger root of the corresponding quadratic equation in $\sqrt t$. Then both $T$ and $U$ have mass at most $t_*$. A set of mass $t$ with class masses $t_1,t_2,t_3$ spans cross pairs of mass $(t^2-\sum_i t_i^2)/2\le t^2/3$. Each vertex set aside has at most $(1-c)n$ neighbours outside its class. Among ordinary vertices each nonexceptional wrong cross pair lies entirely in $T$ or entirely in $U$. Consequently
\begin{equation}\label{eq:finalE}
 E\le (1-c)r+e+2t_*^2/3.
\end{equation}
Appendix~\ref{sec:parameters} verifies that for each allowed loss the preceding estimates give $c\ge0.308$, $c>P$ and $E+B_0\le0.0075$. For $n<1000$ we use integral class sizes. For $n\ge1000$ uniform estimates in terms of $K/n^2$ give $c\ge0.318$.
\end{proof}

\subsection{Correcting the cross pairs}\label{sec:correct}

We count all wrong cross pairs, including exceptional pairs and those incident with vertices set aside in Section~\ref{sec:flow}. To estimate the gain from correcting them, we must account for transversals containing several wrong pairs.

Fix a vertex $v$ and rotate the class names so that $v\in A$ and $A\to B\to C\to A$ is the prescribed cycle. Write $a,b,c$ for the respective masses, without assuming $c\le a\le b$. In local counts at $v$, each incident pair has mass $1/n$, while each wrong cross pair contributes $1/n^2$ to $E$. Put $d=\rho_v$ and $D^\pm=0.2501\pm d/2$. By Section~\ref{sec:rect}, $\alpha_v,\beta_v\ge-0.0001$, so the masses of nonprincipal outgoing and incoming incidences at $v$ are at most $D^+,D^-$, respectively.

Partition the vertices $i\in B$ with $i\to v$ according to whether $i$ uses its principal role on this arc. Write $x,z$ for the respective masses of the principal and nonprincipal cases, and put $r=x+z$. Similarly, for $j\in C$ with $v\to j$ write $y,w$ for the corresponding masses and put $s=y+w$. Thus $r$ and $s$ are the total masses of reversed pairs joining $v$ to $B$ and $C$, respectively. The masses $x$ and $y$ count only those for which $v$ is the unique wrong endpoint. These differ in meaning from $x_v,y_v$ in Section~\ref{sec:rect}. Let $f,g$ be the masses of wrong arcs $v\to B,C\to v$, respectively. Since these directions are prescribed, both endpoints of each such arc are wrong. The arcs counted by $x$ require role $C$ at $v$ and those counted by $y$ require role $B$. Thus $x,y,f,g$ all count nonprincipal incidences at $v$. More than $0.6105(n-1)$ incidences at $v$ are principal, so
\[
 x\le D^-,\qquad y\le D^+,\qquad x+y+f+g\le0.3895.
\]
Put $p=r+f$ and $q=s+g$. Among the $pqn^2$ transversals through $v$ with both incident pairs wrong, the $xyn^2$ choices counted by $x$ and $y$ impose incompatible roles at $v$.

\begin{lemma}[Overlap bound]\label{lem:star}
Suppose $n\ge300$, each class has mass at least $0.308$, and $B_0+E\le0.0075$. For any vertex $v$ with $|\rho_v|\le0.049$, $\alpha_v,\beta_v\ge-0.0001$ and more than $0.6105(n-1)$ principal incidences, the local quantities $p,q,x,y$ at $v$ satisfy
\[
 pq-2xy\le0.016(p+q).
\]
\end{lemma}
\begin{proof}
Fix $v$ and count bad cyclic triangles through $v$ according to the classes of their other two vertices. Each contributes $1/n^2$ to $B_0$. For a lower bound we need only the types $BC,AB,AC,BB,CC$ and may omit $AA$. Whenever a count requires the pair of other vertices to be correct, we can charge $1/n^2$ to $E$ for each wrong cross pair instead.

For $i\in B,j\in C$ the choices with $v\to i$, $j\to v$ and at least one of these arcs wrong have mass $F_*=f(c-s)+g(b-r)-fg$ by inclusion--exclusion. If $ij$ is correct, then $i\to j$ and the cyclic triangle is bad, since at least one of $i,j$ uses inconsistent roles.

Outside $A$ the out- and inneighbours of $v$ have masses $b-r+s$ and $c-s+r$. Since $(n-1)/(2n)\ge0.4983$, their counterparts in $A$ have masses at least $u=0.4983-b+d+r-s$ and $u'=0.4983-c-d+s-r$, respectively. For $i\in B,k\in A$ consider $i\to v\to k$. If $ki$ is correct then $k\to i$. The cyclic triangle is bad whenever $i$ was counted by $z$, since $i$ uses its principal role on $ki$ only. When $i$ was counted by $x$, goodness requires a nonprincipal outgoing incidence at $v$ on $vk$. Such incidences in $A$ have mass at most $D^+-y-f$. This gives $zu+x(u-D^++y+f)_+$, allowing one charge for a wrong pair $ki$. Dually, the $A,C$ pairs give $wu'+y(u'-D^-+x+g)_+$.

For the $B,B$ pairs let $X\subseteq B$ be the set counted by $x$. Each $i\in X$ beats $v$, so $d^-_A(i)\le an-1$. Subtracting this bound and $d^-_C(i)$ from $d^-(i)=(n-1)/2-\delta_i$ gives
\[
 d^-_B(i)\ge n(0.5-a)+1/2-\delta_i-d_C^-(i).
\]
Sum over $X$, subtract $\binom{xn}{2}$ internal arcs and discard arcs into $X$ from the $(r+f-x)n$ vertices in $B\setminus X$ joined incorrectly to $v$. Each surviving $i'\to i$ gives a bad cyclic triangle $v\to i'\to i\to v$, since $i,i'$ both use role $B$ on their pairs with $v$. The number of such arcs is at least
\[
 n^2 x(0.5-a-r+x/2-f)+\sum_{i\in X}(1-\delta_i)-\sum_{i\in X}d^-_C(i).
\]
Use $1-\delta_i\ge -\delta_i^2/2$. Dually, for the $C,C$ pairs use the set $Y$ counted by $y$, with $1+\delta_j\ge-\delta_j^2/2$ for $j\in Y$, and subtract $\sum_{j\in Y}d^+_B(j)$.

Let $D_X$ be the set of arcs from $C$ to $X$ and $D_Y$ the set of arcs from $Y$ to $B$. The two subtractions total
\[
 \sum_{i\in X}d^-_C(i)+\sum_{j\in Y}d^+_B(j)
 =|D_X\cup D_Y|+|D_X\cap D_Y|.
\]
Charge each arc $j\to i$ in the union once to $E$ with weight $1/n^2$. It is wrong and avoids the charges for $F_*$, since at least one of $vi,vj$ is reversed. Each arc in the intersection gives a distinct bad triangle $i\to v\to j\to i$ outside the count for $F_*$, as $i\in X$ and $j\in Y$ impose incompatible roles at $v$. This accounts for the second subtraction. The score terms for $X$ and $Y$ leave the contribution $d^2/2$ of $v$ itself available in $B_0$. Combining the five counts gives
\begin{align}
 B_0+E\ &\ge d^2/2+ F_* +zu+wu'+x(u-D^++y+f)_+ + y(u'-D^-+x+g)_+ \notag\\
 &\hspace{14mm} +x(0.5-a-r+x/2-f)+y(0.5-a-s+y/2-g). \label{eq:star}
\end{align}

\head{Bounding the number of wrong neighbours}
Put $T=x+y$, $S=r+s$, $F=f+g$ and $Q=p+q=S+F$. We have $S\le b+c\le0.692$. Also $f\le b-r$ and $g\le c-s$, so $F_*=f(c-s-g)+g(b-r)\ge0$. If necessary, reverse the vertex order, interchange colours $\I$ and $\II$, and exchange the class labels $B,C$, so that $w\ge z$. Write $w=z+k$ with $k\ge0$. Then $S=T+2z+k$. Replacing each positive part in~\eqref{eq:star} by its argument gives
\begin{align*}
 B_0+E-F_*\ge{}&d^2/2+(c-0.2518+d/2)x+(b-0.2518-d/2)y+(x^2+y^2)/2\\
 &+z(a-0.0034-T)+k(0.4983-c-d+y-2x)+k^2.
\end{align*}
Separate $0.05(T+k)$ from this bound and discard $ky\ge0$. Since $a,b\ge0.308$ and $d^2/4-dy/2+y^2/2\ge y^2/4$, the $z$ and $y$ terms together with $d^2/4$ contribute at least $z(0.3046-T)+y^2/4$. Minimising $k^2+(0.4483-c-d-2x)k$ over $k\ge0$ bounds the rest below by
\[
 d^2/4+(c-0.3018+d/2)x+x^2/2
 -\big(x-(0.4483-c-d)/2\big)_+^2.
\]
Since $c\le1-2\cdot0.308=0.384$ and $|d|\le0.049$, the breakpoint $(0.4483-c-d)/2$ lies in $(0,D^-)$. Up to this point the expression is $(d+x)^2/4+x^2/4+(c-0.3018)x\ge0$. Beyond the breakpoint it is concave in $x$, so only the endpoint $x=D^-$ remains. There the expression equals
\[
 d^2/8+0.2501^2/2+(c-0.3018)D^--(c+0.0519)^2/4.
\]
Dropping $d^2/8$ and using $D^-\ge0.225$ gives a concave lower bound on $0.308\le c\le0.384$ that is positive at both endpoints. Thus
\begin{equation}\label{eq:rstar}
 B_0+E-F_*\ge 0.05(T+k)+y^2/4+z(0.3046-T).
\end{equation}

If $T>0.3046$, use $2z=S-T-k\le0.692-T$ and $y=T-x\ge T-D^-\ge T-0.2746$ in~\eqref{eq:rstar}. The right hand side is at least
\[
 0.05T+(T-0.2746)^2/4-(0.692-T)(T-0.3046)/2
 =0.75(T-0.3904)^2+0.00993377,
\]
a contradiction. Hence $0.05T\le0.0075$, so $T\le0.15$. Since $S=T+2z+k$ and $0.3046-T\ge0.1546>2\cdot0.05$, \eqref{eq:rstar} gives $B_0+E\ge F_*+0.05S$. Thus $S\le0.15$. Since $F\le0.3895$ and $fg\le F^2/4$, we get $F_*\ge(0.308-S-F/4)F\ge0.05F$. Hence $0.05Q\le B_0+E$ and $Q\le0.15$.

\head{The overlap estimate}
Put $H=\min(r,s,S-T)$ and $h=\min(p,q,Q-T)$, so $h\le H+F$. Now discard the two nonnegative terms containing positive parts in~\eqref{eq:star}. The terms involving $f,g$ sum to $F_*-xf-yg=f(c-s-x)+g(b-r-y)-fg\ge(0.308-S)F-F^2/4$. The remaining terms are
\begin{align*}
 &(0.5-a)T+(0.4983-b)z+(0.4983-c)w\\
 &\qquad +(d+z-w)^2/2+zw-S^2/2+rs+(z-w)(r-s).
\end{align*}
We have $H\le S-T$, $H\le s\le S-z$ and $H\le r\le S-w$. Since the excesses of $a,b,c$ over $0.308$ sum to $0.076$, the first line is at least
$0.1903S-0.076\max(T,z,w)\ge0.1143S+0.076H$.
Also $rs+(z-w)(r-s)\ge\min(r,s)^2\ge H^2$, since $z\le r$ and $w\le s$. Combining these estimates and using $(H-0.017)^2\ge0$ and $h\le H+F$ gives
\begin{align*}
 B_0+E &\ge 0.1143Q-Q^2/2+0.1937F+F^2/4+0.076H+H^2\\
 &\ge 0.1143Q-Q^2/2+0.11h-0.017^2.
\end{align*}

We now bound $pq-2xy$ in terms of $h$. If $h=\min(p,q)$, then $pq=h(Q-h)$. If $h=Q-T$, then $\max(p,q)=Q-\min(p,q)\le Q-h$ and
\[
 p(q-y)+q(p-x)\le\max(p,q)(Q-T)\le h(Q-h).
\]
Subtracting $pq-2xy$ from $p(q-y)+q(p-x)$ gives $(p-x)(q-y)+xy\ge0$. Thus if the claimed bound fails,
\[
 0.016Q<pq-2xy\le\min\{pq,\,p(q-y)+q(p-x)\}\le h(Q-h)\le Q^2/4.
\]
Hence $Q>0.064$. If $h\le0.018$, then $h(1-h/Q)\le h(1-h/0.15)\le0.018(1-0.018/0.15)<0.016$, a contradiction. Thus $h>0.018$. Finally $(h-Q/3)^2\ge0$ gives $h(Q-h)\le Qh/3+Q^2/9$, so $h>0.048-Q/3$. Consequently
\[
 B_0+E>0.1143Q-Q^2/2+0.11\max\{0.018,0.048-Q/3\}-0.017^2.
\]
The right hand side is concave on either side of $Q=0.09$. Its values at $0.064,0.09,0.15$ are all at least $0.007586$, a contradiction.
\end{proof}

\begin{proof}[Proof of Lemma~\ref{lem:split}]
Section~\ref{sec:rect} and Lemma~\ref{lem:classes} give the hypotheses of Lemma~\ref{lem:star}. Write $p(v),q(v),x(v),y(v)$ for the local quantities just defined. Concatenate the classes in the order of their principal roles $1,2,3$, preserving the relative order and colours within each class. Relabel the vertices in this order by $[n]$ and give all cross pairs their prescribed colours, obtaining a new colouring for comparison. We identify vertices before and after relabelling and use the original colouring and its principal roles to determine which cross pairs are wrong. Among the triples containing at least one wrong cross pair, let $\mathcal T$ be the set of transversals and $\mathcal G$ the set of triples that were good in the original colouring. All internal triples are unchanged, all transversals become good and no good triple remains on exactly two classes. Every old good triple on exactly two classes used a wrong cross pair, since two correct cross pairs would assign the same role to the two vertices in one class. Every transversal outside $\mathcal T$ was already good. Each old good transversal in $\mathcal T$ is counted once in each set and cancels. The gain is therefore exactly $|\mathcal T|-|\mathcal G|$.

Each wrong cross pair belongs to at least $0.308n$ transversals. Exactly $p(v)q(v)n^2$ transversals have both cross pairs incident with $v$ wrong. Thus the first two terms of inclusion--exclusion give $|\mathcal T|\ge0.308n^3E-n^2\sum_v p(v)q(v)$.
For each wrong cross pair $e$, let $m(e)$ count its good completions in the original colouring. Then $|\mathcal G|\le\sum_e m(e)$, since each triple in $\mathcal G$ is counted at least once. Fix a wrong endpoint of $e$. Every good completion uses the same nonprincipal role as $e$ at this endpoint, on an arc in the opposite direction. There are at most $0.2746n$ choices, since $D^\pm\le0.2501+0.049/2=0.2746$. A pair counted by $x(v)$ has at most $(0.2746-y(v))n$ completions, since it requires role $C$ at $v$ while the arcs counted by $y(v)$ require role $B$. The dual bound for $y(v)$ is $(0.2746-x(v))n$. The $nx(v)$ pairs of the first kind lose $ny(v)$ choices each, and the $ny(v)$ pairs of the second kind lose $nx(v)$ each. Each discounted pair has a unique wrong endpoint, so it receives only one discount. Thus $|\mathcal G|\le0.2746n^3E-2n^2\sum_v x(v)y(v)$. Since each wrong cross pair contributes at both ends, $\sum_v(p(v)+q(v))=2nE$. By Lemma~\ref{lem:star} the gain is at least
\[
 (0.308-0.2746)n^3E-n^2\sum_v(p(v) q(v)-2x(v)y(v))
 \ge (0.0334-2\cdot0.016)n^3 E.
\]
Since $0.0334-2\cdot0.016=0.0014>0$, extremality forces $E=0$. On a correct cross pair the endpoint with the smaller principal role comes first. Thus the classes are consecutive intervals with all cross pairs as prescribed.
\end{proof}

\section*{Supplementary material}
The \href{https://github.com/HbZhao1/ordered-rainbow-triangles/tree/eea0e3f4563af1cb6b5f853293299434cf83d37a}{repository \texttt{HbZhao1/ordered-rainbow-triangles}, commit \texttt{eea0e3f4563a}}, contains the programs, inputs, certificate, reference logs and reproduction instructions for Appendices~\ref{sec:minor}--\ref{sec:parameters}. The verification supplement gives additional implementation details for Appendices~\ref{sec:local-roles} and~\ref{sec:parameters}.

In the \texttt{verification} directory, \texttt{unified.cpp} checks Lemma~\ref{lem:local} and \texttt{boxes.cpp} performs the local tests for Lemma~\ref{local:exclude}. The script \texttt{verify\_intervals.py} checks \texttt{class\_intervals.csv} for $n<1000$, and \texttt{verifyclasses.py} checks the uniform estimates for $n\ge1000$. The script \texttt{check\_constants.py} checks the numerical constants and coverage of the orders. To reproduce all the main computations, run \texttt{bash reproduce.sh} in that directory. No external data are required.

\section*{Declaration on the use of AI}
The authors used generative AI tools to assist in discussing proof strategies, checking proofs, searching the literature, and improving exposition.

\appendix

\section{A principal role at smaller orders}\label{sec:minor}

At a least counterexample, deleting any vertex leaves at most $g(n-1)$ good triples. Since $F(n)\ge g(n)+1$, this gives the degree hypothesis below.

\begin{lemma}\label{lem:local}
Let $10\le n\le448$ and suppose that $F(n)>g(n)$. Consider an extremal colouring in which every vertex has good degree at least $g(n)-g(n-1)+1$. At each vertex $v$ there is a role that occurs on a strict majority of the outgoing incidences and on a strict majority of the incoming incidences at $v$. This role occurs on more than $0.6105(n-1)$ incident pairs. For $n\ge176$ the same conclusion holds with $0.615$ in place of $0.6105$.
\end{lemma}

\begin{proof}
We use the two conflicting paths of Section~\ref{sec:major}, now with integer counts. Rounding the centre of the tournament scores upwards lets us bound the number of assigned bad triangles and the score deviations together.

\head{Candidate tuples}
Fix any vertex $v$. Put $N=n-1$, $e=N\bmod 2$, $m=\lceil N/2\rceil$ and $Q=g(n)-g(n-1)+1$. Section~\ref{sec:prelim} gives $8Q-N^2\ge7$. Use $A=N^+(v),B'=N^-(v)$ and the sets $A_i,B_i$ and link graphs $G_i$ of Section~\ref{sec:major}. Since
\[
 \sum_i |A_i||B_i|\ge\sum_i|G_i|\ge Q>|A||B'|/2,
\]
the scalar product of the two vectors of role proportions exceeds $1/2$. It is at most the largest coordinate of either vector, so each side has a strict majority role. Distinct majority roles of proportions $a,b$ would give scalar product at most $a(1-b)+(1-a)b\le1/2$. Thus the majorities agree. Suppose now that the incidence bound fails at $v$. As before, rotate the labels and if needed reverse the arcs and the cyclic order of the labels to make role $2$ the majority and role $3$ the least frequent overall.

Put $z_u=d^+(u)-m$, $r=z_v$ and $c_u=z_u(z_u+1)/2$. All scores refer to the resulting orientation. Since $2m=N+e$, reversing the arcs replaces $z_u$ by $-z_u-e$. Then $c_u\ge\max(0,z_u)$ by integrality. Since $z_u=\delta_u-e/2$ and $\sum_u\delta_u=0$, we have $\sum_u c_u=\tfrac12\sum_u\delta_u^2-en/8$. Thus $T(n)=P(n)-en/8$ and~\eqref{eq:energy} give
\begin{equation}\label{eq:small-energy}
 K+\sum_{u\ne v}c_u\le B:=T(n)-g(n)-1-c_v.
\end{equation}
Write $d=|A|$, $s=|A_2|$, $t=|B_2|$ and
\[
 X=d-s,\quad Y=N-d-t,\quad C=Q-st,\quad M=XY-C .
\]
All link pairs lie in the two rectangles $A_2\times B_2$ and $(A\setminus A_2)\times(B'\setminus B_2)$. At least $Q$ of their $st+XY$ pairs are present, so at most $M$ are missing. Enumerate tuples $(n,d,s,t)$ with $0\le d\le N$, $d/2<s\le d$, $(N-d)/2<t\le N-d$, $B,M\ge0$ and $2000(s+t)\le1221N$ for $n<176$, or $2000(s+t)\le1230N$ otherwise. The enumeration checks $XY>2M$. Write $x=|A_1|$ and $f=|B_3|$. The pairs in $A_1\times B_3$ and $A_3\times B_1$ are missing, so $xf+(X-x)(Y-f)\le M$. If $f>Y/2$, then $x>X/2$ by the choice of role $3$, making the left side greater than $XY/2$. Hence $f\le Y/2$ and $Xf\le M$.

\head{The link and the scores}
Fix an integer $W\ge\lfloor M/X\rfloor$ with $X(Y-W)>M$. Let $S$ consist of the vertices of $A_1$ of link degree greater than $W$, and put $h=|S|$. For $a\in A_2$ write $i_a=t-\deg_{G_2}(a)$ and $j_a=d^+_S(a)$, with sums $D,q$ respectively. Vertices in $A_1\setminus S$ have link degree at most $W$, and those in $A_3$ have link degree at most $f\le W$. Together they miss at least $(X-h)(Y-W)$ pairs to $B'\setminus B_2$. Thus
\[
 0\le D\le R:=M-(X-h)(Y-W),\qquad X-\lfloor M/(Y-W)\rfloor\le h\le X.
\]
Since $|G_2|=st-D$, the link has at least $C+D$ edges outside $G_2$. At most $(X-h)W$ of these avoid $S$. Put $z=(\sum_{u\in S}z_u)_+$. There are at most $h(X-h)+\binom h2$ arcs with tail in $A\setminus A_2$ and head in $S$, including the $\binom h2$ arcs inside $S$. The arcs from $A_2$ to $S$ contribute $q$ more. Summing $d^+_{B'}(u)=1+d^-_A(u)+z_u-r$ over $S$ gives
\begin{equation}\label{eq:local-link}
 C+D\le |G_1|+|G_3|\le L(h)+q+z,\qquad
 L(h)=(X-h)W+h(X-r)-\tbinom h2.
\end{equation}

For a threshold $T\ge1$ call $b\in B_1$ high if $d^+_{B_2}(b)\ge T$, and let $H$ count such vertices. If $K_{vb}$ counts bad triangles through $vb$, every arc from $A_2$ to $b$ contributes one to $K_{vb}$. Hence
$d^+_{B'}(b)=d^-_A(b)+z_b-r-1\le X+K_{vb}+c_b-r-1$.
The high vertices send at least $HT$ arcs to $B_2$ and span $\binom H2$ arcs. Summing gives
\begin{equation}\label{eq:small-high}
 \sum_{b\ \mathrm{high}}(K_{vb}+c_b)\ge E(H,T):=\big(H(T-X+r)+\tbinom{H+1}2\big)_+ .
\end{equation}

By~\eqref{eq:small-energy}, $z\le\sum_{u\in S}c_u\le B-K$. To sharpen this bound, count arcs from $A$ to $B'$. Each gives a cyclic triangle through $v$, and at most $st+XY-(X-h)(Y-W)=Q+R$ of these are good. Summing outdegrees over $A$ gives
\[
 \sum_{u\in A}z_u\le G+K,\qquad G=Q+R+\tbinom d2-dm .
\]
Suppose $z>0$. If $e=0$, then $\sum_{u\in B'}z_u=-r-\sum_{u\in A}z_u$, so $z+\sum_{u\in B'}z_u\le B-K$ gives $z\le B+G+r$. If $e=1$, sum $c_u+z_u\ge 2z_u$ on $S$ and $c_u+z_u\ge-1$ on $A\setminus S$ to obtain $2z-(d-h)\le\sum_{u\in A}(c_u+z_u)\le B+G$. Including $z=0$ gives
\begin{equation}\label{eq:small-scores}
 z\le
 \begin{cases}
 (B+G+r)_+ & (e=0),\\
 \big\lfloor (B+G+d-h)_+/2\big\rfloor & (e=1).
 \end{cases}
\end{equation}

\head{Charging conflicting paths}
Use the assignment of Lemma~\ref{lem:paths} with this choice of $S$ and the paths in Fig.~\ref{fig:paths}. For $a\in A_2$ write $J_a$ for $c_a$ plus the number of bad triangles assigned to pairs $(a,b)$ with $b\in B_1$. Since these triangles are distinct and $\sum_{u\in S}c_u\ge z$, we have $\sum_{a\in A_2}J_a\le F:=B-z$ by~\eqref{eq:small-energy}.

Fix $a$ and write $i=i_a,j=j_a$. Call $k\in\{1,2\}$ admissible if $k\le\min(j,t-i)$. For each such $k$, the high vertices at threshold $T_k=t-i+1-k$ are precisely those in $H_k(a)$. Put $H=|H_k(a)|$. Each vertex of $B'\setminus B_2$ reached by fewer than $k$ of the prescribed paths misses at least $j-k+1$ link pairs from the $j$ outneighbours of $a$ in $S$. No such path reaches $B_3$, so this estimate applies to all of $(B'\setminus B_2)\setminus N_k(a)$. At most $R-D\le R-i$ pairs are missing from $S\times(B'\setminus B_2)$. Thus
\[
 |N_k(a)|\ge L_k:=Y-\left\lfloor\frac{R-i}{j-k+1}\right\rfloor .
\]
When $k=1$ each of the $j$ neighbours supplies at least $W+1$ endpoints, so replace $L_1$ by $\max\{L_1,W+1\}$.

For each admissible $k$, let $J_{a,k}^{\mathrm{low}}$ be $c_a$ plus the charges at $a$ from pairs $(a,b)$ with $b\notin H_k(a)$. Every cyclic triangle through $v$ has exactly one vertex in $B'$. Thus the counts $K_{vb}$ in~\eqref{eq:small-high} are disjoint and omit all triangles charged in $J_{a,k}^{\mathrm{low}}$. The score costs at $a$, at high vertices and on $S$ are also disjoint. Hence $E(H,T_k)+J_{a,k}^{\mathrm{low}}\le F$.

Put $I=d^+_{B_1}(a)$. Since $t-i+j+I\le m+z_a$ and $m-t=Y+r+e$, we have $I\le Y+r+e+i-j+c_a$. Lemma~\ref{lem:paths} gives $J_{a,k}^{\mathrm{low}}\ge c_a+k(L_k-H)-(k-1)I$. As $k\le2$, this yields
\[
 b_k(H):=k(L_k-H)+(k-1)(j-Y-i-r-e)\le J_{a,k}^{\mathrm{low}}\le J_a,
 \qquad E(H,T_k)+b_k(H)\le F .
\]
For each admissible $k$ separately, let $H_k^{\max}$ be the largest integer $0\le H\le Y$ with $E(H,T_k)\le F$ and $E(H,T_k)+b_k(H)\le F$. If any admissible $k$ has no such $H$, discard $(i,j)$. Otherwise, since each $b_k$ decreases with $H$,
\[
 \gamma(i,j):=\max\bigl(\{0\}\cup\{b_k(H_k^{\max}): k\text{ admissible}\}\bigr)\le J_a.
\]

\head{A linear test}
Any actual configuration satisfies $q-D\ge C-L(h)-z$ by~\eqref{eq:local-link}. To rule this out, seek $p\in\{0,\ldots,5\}$ with $P=5(C-L(h)-z)-pF>0$. For every remaining pair with $0\le i\le\min(t,R)$, $1\le j\le h$ and $\gamma(i,j)\le F$, require
\[
5(j-i)\le p\gamma(i,j)+P i/R,\qquad\text{strictly if }i>0,
\]
taking $i/R=0$ when $R=0$. The test is automatic for $j=0$. Sum over $a$ using $\sum_a\gamma(i_a,j_a)\le F$. If $D>0$, some $i_a>0$, so the sum is strict even before we use $D\le R$. If $D=0$, the terms involving $i_a/R$ vanish and $P>0$. In either case
\[
5(q-D)<pF+P=5(C-L(h)-z),
\]
a contradiction.

The program \texttt{unified.cpp} first tries $W=\max(\lfloor M/X\rfloor,\lfloor wY/10\rfloor)$ for $w=3,4,2,1,5,6$, omitting inadmissible choices. With $p=5$, $P=5(C-L(h)-B)$ is independent of $z$. To obtain a uniform lower bound on $P$, maximise $L$ by clipping $X-r-W$ to the allowed interval for $h$, since $L(h+1)-L(h)=X-r-W-h$. Use only $E(H,T_k)\le B$ to cap $H$ and replace $F$ by $B$ in the test $\gamma\le F$. Replacing $h,R$ by $X,M$ in the path bounds and linear test enlarges the range of $(i,j)$, can only lower $\gamma$ and decreases $i/R$ when $i>0$ and $R<M$. Thus success still suffices. The summation always uses $\sum_a J_a\le B-z$.

For a remaining tuple it suffices to find one admissible $W$ for which every allowed $h$ passes. First try $p=5$ with the actual $h,R$ and both restrictions on $H$, again relaxing $F$ to $B$ in the feasibility tests. If needed, test each $0\le z\le B$ satisfying~\eqref{eq:small-scores}, allowing a separate $p$ for each. For fixed $i$, $\gamma$ is nondecreasing in $j$ since each $b_k$ increases weakly and the allowed high counts can only shrink once $k$ applies. Thus the program skips to the first $j$ beyond the limit certified by the current $\gamma$, and stops when $\gamma>F$ or the pair is impossible. It omits $i$ and all larger values once $5R(h-i)<Pi$.

All calculations use signed $64$-bit integers. Here $B\le218$ by the recursion, $R\le M<N^2$ and $|L|,|P|,|G|<50N^2$, leaving ample room for products with $i\le N$. Of $4\,168\,199$ tuples, only $17$ require refinement. All are excluded.
\end{proof}

\section{Proof of Lemma~\ref{local:exclude}}\label{sec:local-roles}

Suppose that some $n\in[10,448]\setminus\mathcal{S}$ is a least counterexample to Theorem~\ref{thm:main}, and fix an extremal colouring. We compare the number of transversals lost at a wrong cross pair with the number of good triples charged to that pair. We divide the difference between its endpoints and bound the total at each vertex. The allowance for these local bounds comes from the loss incurred by splitting into unequal classes.

Put
\[
 m=n-1,\quad \epsilon=\mathbf{1}_{\{n\text{ even}\}},\quad B=T(n)-g(n)-1,\quad D=g(n)+1-g(n-1).
\]
By minimality every good degree is at least $F(n)-g(n-1)\ge D$. Summing gives
$(n-3)(g(n)+1)\le(n-3)F(n)\le ng(n-1)$, so $nD\le3(g(n)+1)$. Since $T(n)\ge F(n)\ge g(n)+1$, we also have $B\ge0$. These two tests exclude $35$ orders outright. In the remaining $304$, direct substitution gives $B>0$.

\head{Vertex profiles}
The degree bound allows us to apply Lemma~\ref{lem:local} at every vertex. Use the classes and principal neighbourhoods $X_v,Y_v$ of Section~\ref{sec:rect}, now counting without normalisation. At $v$ write $(p,q,x,y)=(p_v,q_v,x_v,y_v)=(d^+(v),d^-(v),|X_v|,|Y_v|)$ and let $k=k_v$ count bad triangles through $v$, of which $h_{uv}$ also contain $u$. Set $z_v=p-q=2\delta_v$ and $E_v=(z_v^2-\epsilon)/4$. Since $T(n)=P(n)-\epsilon n/8$ and $\sum_v k_v=3K$, equation~\eqref{eq:energy} gives
\begin{equation}\label{local:energy}
 \sum_v E_v+2K\le2B,\qquad \sum_v(3E_v+2k_v)\le6B .
\end{equation}
Enumerate integer profiles $(p,q,x,y,k)$ with $k\ge0$, $p+q=m$, $p/2<x\le p$, $q/2<y\le q$ and $x+y>\mu m$, where $\mu=0.6105$ for $n<176$ and $0.615$ otherwise. By~\eqref{local:energy}, $\sum_{u\ne v} E_u+2(K-k)\le2B-E_v-2k$. At most $(p-x)(q-y)$ good triples use a nonprincipal role at $v$, so at least $D-(p-x)(q-y)$ pairs in $X_v\times Y_v$ are good. Hence we require
\[
 f:=2B-E_v-2k\ge0,\qquad M_v:=xy+(p-x)(q-y)-D\ge0 .
\]
We call entries of $X_v\times Y_v$ that do not complete a good triple with $v$ \emph{misses}. In this appendix $M_v$ is an integer upper bound on the number of misses. In Section~\ref{sec:rect} it denotes the actual number of misses divided by $n^2$.

Write $z=z_v$. The $m$ values $z_u=2\delta_u$ with $u\ne v$ have sum $-z$ and squared sum at most $4f+\epsilon m$. Cauchy--Schwarz gives $m(4f+\epsilon m)\ge z^2$ for any actual profile. For a set $S$ of $t$ other vertices, applying it to $\mathbf 1_S-t/m$ and $(z_u+z/m)_{u\ne v}$ bounds $\sum_{u\in S}z_u$ from above by
\[
 \frac{\sqrt{t(m-t)\big(m(4f+\epsilon m)-z^2\big)_+}-tz}{m}.
\]
The positive part allows evaluation even when a candidate violates the Cauchy--Schwarz condition. Summing $|z_u|\le2E_u$ for odd $n$ or $|z_u|\le1+E_u$ for even $n$ over the set, its complement or both gives further upper bounds, namely $f-z/2$ for odd $n$ and $t+f,m-t+f-z,(m+f-z)/2$ for even $n$. Let $U_p(t)$ be the minimum of the applicable bounds, including the displayed one. Define $U_q(t)$ by replacing $z$ with $-z$ throughout. The sum therefore lies in $[-U_q(t),U_p(t)]$. For the integer tests we round the square root down before division and truncate the quotients towards zero. This preserves upper bounds on integer sums, since the numerator needed to certify such a sum after clearing denominators is integral.

Reversing the vertex order and interchanging $\I,\II$ preserves the good triples and reverses every arc. It takes $(p,q,x,y,k)$ to $(q,p,y,x,k)$, preserving $E_v$. The number of cyclic triangles through $v$ is
\[
 \sum_{u\in N^+(v)}d^+(u)-\binom p2
 =\frac{m(m+2)+2z-z^2+4\sum_{u\in N^+(v)}z_u}{8}.
\]
This count lies between $D+k$ and $D+M_v+k$. Substituting $-U_q(p)$ for the sum of the $z_u$ must therefore give at most $D+M_v+k$, and substituting $U_p(p)$ must give at least $D+k$.

For $(t,s)=(x,y),(p-x,q-y)$ the $t$ vertices of $X_v$ or $N^+(v)\setminus X_v$, respectively, send at least $(tm-U_q(t))/2-\binom t2-t(p-t)$ arcs to $N^-(v)$. At most $ts$ give good triples and the rest give bad triangles. Thus we require $t(t+1-z)-U_q(t)\le2(ts+k)$ and its counterpart under reversal. Call the profiles passing these tests \emph{retained}. Every actual profile and its reversal are retained.

\head{Class sizes}
Let $x_*,s_*$ be the respective minima of $\min(x,y)$ and $x+y$ over retained profiles. A vertex in class $1$ needs $s_*$ later vertices, one in class $3$ needs $s_*$ earlier ones, and one in class $2$ needs $x_*$ on each side. Hence the first and last $x_*$ vertices belong to classes $1$ and $3$, respectively. These two class sizes lie in $[x_*,n-s_*]$ and the other in $[2s_*-n,n-2x_*]$. Since $2s_*>2\mu(n-1)>n$, all classes are nonempty. Allow all permutations of the resulting triples. At a fixed vertex $v$, called the centre, let $a,b$ denote the sizes of the successor and predecessor classes in cyclic role order, $c=n-a-b$ the size of its own class, and put
\[
 L=g(n)-abc-g(a)-g(b)-g(c)\ge0
\]
by Lemma~\ref{lem:balanced}.

\head{The local target}
Let $P=P_v,Q=Q_v$ count wrong cross pairs at $v$ to the successor and predecessor classes. A wrong cross pair $e$ excludes $\ell_e$ transversals from the count with all pairs correct, where $\ell_e$ is the third class size. Two exclusions overlap only at a transversal counted in $P_vQ_v$ at their common vertex $v$. Thus by inclusion--exclusion at most $abc-\sum_e\ell_e+\sum_v P_vQ_v$ transversals have all pairs correct.

For a wrong cross pair $e=u\to v$, a good completion must enter $u$ and leave $v$, using the role prescribed by $e$ at each endpoint. If $u$ is wrong, there are at most $q_u-y_u$ choices for the third vertex. If $v$ is wrong, there are at most $p_v-x_v$ choices. To bound the total charge to $e$, let $c_e$ be the corresponding bound when only one endpoint is wrong. When both are wrong, put $c_e=\tfrac12\min\{q_u-y_u,p_v-x_v\}$, since the rule below splits the charge between two pairs.

Every good triple meeting exactly two classes has a wrong cross pair, since its two vertices in one class use distinct roles. For each good triple containing a wrong cross pair, charge one unit to such a pair with a single wrong endpoint if possible. Otherwise choose a wrong cross pair in the triple. Both endpoints are wrong, and at least one lies on a second cross pair of the triple. It uses the same wrong role on that pair, so the second pair also has two wrong endpoints by our case assumption. Charge half a unit to each of these two pairs. Thus each $e$ receives at most $c_e$ in total.

Set $T=\lfloor3B/2\rfloor$, $W=20T$, $b_v=\min(T,E_v+2k_v)$ and
\[
 w_{vu}=5T+4(b_v-b_u),\qquad
 R_v=WPQ-\sum_{e=vu} w_{vu}(2\ell_e-2c_e)
\]
where the sum runs over wrong cross pairs incident with $v$, in either direction. Since $B$ is a positive integer and $0\le b_v\le T$, we have
\[
 1\le T\le w_{vu}\le9T,\qquad w_{vu}+w_{uv}=10T=W/2.
\]
The endpoint with larger $b_v$ receives the larger weight. By minimality the classes contribute at most $g(a)+g(b)+g(c)$ internal good triples. Combining this with the two counts above gives
\[
 F(n)\le g(n)-L+\sum_v P_vQ_v-\sum_e(\ell_e-c_e)
       =g(n)-L+\frac1W\sum_v R_v .
\]
To obtain $\sum_v R_v\le WL$, we seek a common $\lambda\in[0,1]$ for each order such that every centre satisfies
\begin{equation}\label{local:target}
 R_v\le WL\left(\frac{\lambda}{n}
       +\frac{(1-\lambda)(3E_v+2k)}{6B}\right).
\end{equation}
For each $n$ the sixth input on its grouped line in \texttt{boxes.log} is $100\lambda$. This fixes $\lambda$ for all centres of that order. For this local test we may take $x\le y$ by reversing the whole colouring if necessary. This interchanges $a,b$ and $P,Q$, preserving $c_e$, the weights and both sides of~\eqref{local:target}.

\head{Restrictions at the centre}
Call the $P$ pairs list $1$ and the $Q$ pairs list $2$, so $\ell_e=b,a$ respectively. Among the $x$ principal outgoing and $y$ principal incoming incidences at $v$, exactly $a-P$ and $b-Q$, respectively, have the other endpoint correct. The remaining counts are $X=x-a+P$ and $Y=y-b+Q$. They include principal incidences at $v$ within its own class, since two endpoints in that class cannot both be correct. A pair in list $1$ correct at $v$ must point towards $v$, since the other direction would make both ends correct. Dually a pair in list $2$ correct at $v$ points away. Thus at most $r_1=\min(P,Y)$ and $r_2=\min(Q,X)$ entries respectively are correct at $v$. Require $X,Y\ge0$ and $P+Q-r_1-r_2\le m-x-y$.

In $X_v\times Y_v$ take columns indexed by $X_v$ and rows by $Y_v$. Select $i$ of the $X$ columns and $j$ of the $Y$ rows whose indexing neighbour $u$ is wrong on $uv$. A selected column contains at most $p_u-x_u$ good entries, since completing $v\to u$ requires a nonprincipal outgoing incidence at $u$. Similarly a selected row contains at most $q_u-y_u$ good entries.
Let $N(t,f)$ be the maximum sum of $p_u-x_u$ over at most $t$ retained profiles of total $E_u$ at most $f$, with repetitions. The selected neighbours are distinct and $\sum_{u\ne v}E_u\le f$. For each selected row use the profile of its neighbour in the reversed colouring. This profile is retained, has the same $E_u$ and exchanges the two capacity bounds. The maximisation allows this choice independently for each neighbour, so $N(i+j,f)$ bounds the mixed sum. The union of the columns and rows contains $iy+jx-ij$ entries and at most $M_v$ misses, giving
\[
iy+jx-ij\le M_v+N(i+j,f).
\]
Test $(i,j)=(X,0),(0,Y),(X,Y)$.

\head{Restrictions on one pair}
For a cross pair $u\to v$ wrong at $u$, write $h=h_{uv}$, $I=1$ if $v$ is correct on this pair and $I=0$ otherwise, and $t_+=\max(t,0)$. Put
\[
\begin{aligned}
 m_0&=(y_u+y_v-q_v+1-I-h)_+,& A&=(x_u+y_u-q_v+1-h)_+,\\
 C&=(x_v+y_u-q_u-h)_+,& j&=I(x_v-q_u+y_u)_+ .
\end{aligned}
\]
As in Lemma~\ref{lem:rect}, all but at most $h$ members of $Y_u$ beat $v$. These vertices and the $y_v-I$ members of $Y_v\setminus\{u\}$ lie in $N^-(v)\setminus\{u\}$, of size $q_v-1$. Hence $|Y_u\cap Y_v|\ge m_0$. Since $v\notin X_u$ and $X_u$ is disjoint from $Y_u$, at least $A$ members of $X_u$ lie in $N^+(v)$. Also $v$ beats at most $q_u-y_u+h$ inneighbours of $u$, so $|X_v\cap N^+(u)|\ge C$.

Pairing common principal inneighbours with vertices of $X_u\cap N^+(v)$ gives at least $m_0 A$ pairs. Each pair that is good at $u$ gives a distinct bad triangle at $v$ avoiding $u$, since the roles at the common inneighbour differ. Similarly, using $X_v\cap N^+(u)$ gives at least $m_0 C$ pairs, each missing at $v$ or giving a distinct bad triangle at $u$ avoiding $v$. When $I=1$, the extra row $u$ at $v$ is disjoint from the common rows and has at most $q_u-y_u$ good entries, giving at least $j$ further misses. Thus
\begin{equation}\label{local:pair}
 j\le M_v,\qquad m_0 A\le M_u+k_v-h,\qquad m_0 C+j\le M_v+k_u-h .
\end{equation}

\head{Bounding the two lists}
For each list, form candidate entries from all retained profiles of $u$, all integers $0\le h\le\min(k_u,k_v)$ and the cases below, subject to the restrictions on individual pairs. A wrong tail needs a nonprincipal outgoing incidence and a wrong head a nonprincipal incoming incidence. With centre $v$, the possible lists for $uv$ are as follows.
\[
\begin{array}{lcc}
 \text{Wrong endpoints} & \text{List for }u\to v & \text{List for }v\to u\\ \midrule
 u\text{ only} & 1 & 2\\
 v\text{ only} & 1 & 2\\
 u\text{ and }v & \text{either} & \text{either}\\
 \text{neither} & \text{excluded} & \text{excluded}
\end{array}
\]
If exactly one endpoint is wrong, the arc must be reversed, since in the prescribed direction one correct endpoint forces the other to be correct. Thus $u\to v$ puts $u$ in the successor class of $v$ and $v\to u$ in the predecessor class. If both endpoints are wrong, we allow either list, although each actual pair belongs to just one. Apply~\eqref{local:pair} at each wrong end, reversing as needed. Write $j_e$ for the row or column bound $j$ at the centre $v$ when correct, and zero otherwise. Set $C_e=3E_u+2(k_u-h)$. For the actual pairs, $k_u-h$ counts bad triangles through $u$ avoiding $v$. This count is at most $K-k$, and each such triangle contributes at most three times to $\sum_e(k_u-h)$. Thus $\sum_e C_e\le3\sum_{u\ne v}E_u+6(K-k)\le3f$. Each bad triangle through $v$ contributes at most twice to $\sum_e h$, and the rows or columns in each list are disjoint. We therefore impose
\[
 E_u+2(k_u-h)\le f,\quad \sum_e C_e\le3f,\quad
 \sum_e h\le2k,\quad \sum_{e\text{ in list }i}j_e\le M_v .
\]
The first constraint applies to each entry, the next two to both lists together and the last to each list separately, since rows and columns may intersect. Each actual pair gives a candidate entry for its list. The sums count distinct pairs separately even when they give the same entry. The program bounds groups of candidates simultaneously.

For nonnegative prices $\alpha,\beta,\gamma_1,\gamma_2$, let $B_i$ be the minimum over candidates for list $i$ of
\[
 w_{vu}(2\ell_e-2c_e)+\alpha C_e+\beta h+\gamma_i j_e ,
\]
and $A_i$ the minimum restricted to entries wrong at $v$. Empty candidate sets have minimum $+\infty$ and terms of multiplicity zero are omitted. At least $P-r_1$ actual pairs in list $1$ are wrong at $v$. Since $B_1\le A_1$, the total for this list is at least $(P-r_1)A_1+r_1B_1$. Applying the same argument to list $2$ and subtracting the upper bounds on the resource costs gives
\begin{equation}\label{local:price}
 R_v\le WPQ+3f\alpha+2k\beta+M_v(\gamma_1+\gamma_2)
 -(P-r_1)A_1-r_1B_1-(Q-r_2)A_2-r_2B_2 .
\end{equation}

Enlarging the candidate sets or lowering the minima subject to $B_i\le A_i$ preserves this upper bound. We may also discard a case if the minimum total cost of its resources alone exceeds their budget.

If $P=Q=0$, then $R_v=0$. For the other choices $0\le P\le a$, $0\le Q\le b$ passing these tests, \texttt{boxes.cpp} verifies~\eqref{local:target} using the least bound from~\eqref{local:price} over $32$ price vectors. It groups centres and class sizes, using upper bounds on $R_v$ and lower bounds on its allowance within each group. The price vector may vary from case to case. The supplement gives the prices, grouping rules and integer bounds. The $304$ orders require $1\,871\,963$ trials including refinements, with no unresolved cases. The symmetry of $L$ in the class sizes makes it independent of the centre. Summing~\eqref{local:target} with the common $\lambda$ and using~\eqref{local:energy} gives $\sum_v R_v\le WL(\lambda+1-\lambda)=WL$, so $F(n)\le g(n)$, a contradiction. \qed

\section{Verification of the class bounds}\label{sec:parameters}

We complete the proof of Lemma~\ref{lem:classes} in the two ranges of Section~\ref{sec:prelim}. For each admissible $n,K$ we first choose parameters satisfying Lemma~\ref{lem:rect}. We then bound the exceptional sets and apply the inequalities of Section~\ref{sec:flow} to the class masses $c\le a\le b$, proving $c\ge0.308$ and $E+B_0\le0.0075$.

In the parameter tests $j$ denotes the parameter in Lemma~\ref{lem:rect}, independently of the reversal mass in Lemma~\ref{lem:cut}. To check~\eqref{eq:rect2}, put $x=A_0+h-\theta$ and subtract the right side from the left. Dropping $X^3\ge0$ leaves
\[
 (2j+x)X^2-\big(2j(3\theta-l-j)+j^2\big)X
 +2j\big((\theta-l)(2\theta-j)-D\big)-xj^2.
\]
This quadratic is a lower bound for the difference on $0\le X\le j$. A positive leading coefficient and a strictly negative discriminant make it positive for every real $X$, proving~\eqref{eq:rect2}.

\subsection{Integral class sizes below 1000}

Put $B=P(n)-g(n)-1$ for $n\in\calS$ and $B=P(n)-g(n)$ for $449\le n\le999$. In either case~\eqref{eq:energy} gives $K+\tfrac12\sum_v\delta_v^2=n^2B_0\le B$. Write $\xi=1$ for even $n$ and $0$ for odd $n$. Since $\delta_v^2\ge\xi/4$ for every vertex, $0\le K\le B-\xi n/8$.

For each of these $651$ orders the rows of \texttt{class\_intervals.csv} partition this integer range into intervals $[K_0,K_1]$. A row gives seven integers
\[
 (n,K_0,K_1,10^6\theta,2m,q,H_0).
\]
Here $m>1$ is a local parameter, integral for odd $n$ and half-integral for even $n$, so $m-\delta_v$ is integral. We require $q>m-1$ and $H_0\ge0$. Use $\theta=0.055$ for $n\ge449$ and one of $0.052,0.053,\ldots,0.057$ for $n\in\calS$. Set
\[
 d=(m-1)/n,\quad h=H_0/n,\quad l=d+h,\quad j=(q-1)/(2n)+h .
\]
Use $A_0=0.25+d/2$ and $D=K_1/n^2+0.000008$.

Check the parameter ranges in Lemma~\ref{lem:rect}, inequality~\eqref{eq:rect1} and the discriminant test above. A vertex is ordinary exactly when $|\delta_v|\le m-1$. A pair of ordinary vertices is exceptional if it lies in more than $H_0$ bad triangles or if $|\delta_u-\delta_v|\ge q$.

If $i$ vertices are set aside, each contributes at least $m^2/2$ to the score term and each other vertex contributes at least $\xi/8$. Thus $im^2/2+(n-i)\xi/8\le B-K_0$. We use
\[
 0\le i\le\left\lfloor\frac{8(B-K_0)-\xi n}{4m^2-\xi}\right\rfloor,\qquad
 r=i/n,\qquad V_0=B-K_0-im^2/2 .
\]
To bound the score integral on any set $S$ of ordinary vertices, first use $\sum_v\rho_v=0$ to obtain
\[
 \left|\int_S\rho\right|
 =\left|\int_{[n]}(\mathbf1_S-1/2)\rho\right|
 \le \tfrac12\left(\int_{[n]}\rho^2\right)^{1/2}
 \le\sqrt{(B-K_0)/(2n^3)}.
\]
Applying Cauchy--Schwarz on $S$ alone and using $\sum_{v\in S}\delta_v^2/2\le V_0$ gives the alternative bound $\sqrt{2V_0/n^3}$. Hence we may take
\[
 \sigma=\min\!\left\{\sqrt{(B-K_0)/(2n^3)},\sqrt{2V_0/n^3}\right\}.
\]

On an ordinary pair failing the score-difference test, $|\delta_u-\delta_v|\ge q>m-1$, so the signs are opposite. The absolute deviations sum to at least $q$ and are at most $m-1$ each. Minimising their product at an endpoint gives $|\delta_u\delta_v|\ge(m-1)(q-m+1)$. The sums of squares of positive and negative ordinary deviations add up to at most $2V_0$, so their product is at most $V_0^2$. This bounds the sum of $\delta_u^2\delta_v^2$ over failing pairs. Each bad triangle accounts for three pair incidences. Thus we can bound the mass failing the score test by $e_0$ and the total exceptional mass by $e$, where
\[
 e_0=n^{-2}\left\lfloor\frac{V_0^2}{(m-1)^2(q-m+1)^2}\right\rfloor,\qquad
 e=e_0+3K_1/(n^2(H_0+1)).
\]
Between two specified classes each bad triangle uses at most one arc in a given direction and at most two in total. Adding the score allowance $e_0$ in both cases gives $e_1=(e+2e_0)/3$ and $e_2=(2e+e_0)/3$.

\head{Verification for a fixed row}
For each admissible $i$, let $cn$ run from $\lceil c_*n\rceil$ to $\lfloor n/3\rfloor$. If $c\ge0.308$ and $c>P$, put $t_{\mathrm{int}}=\lfloor nt_*\rfloor/n$, where $t_*$ is the real upper bound defined after~\eqref{eq:smalltu}. Both $|T|/n$ and $|U|/n$ are multiples of $1/n$, so each is at most $t_{\mathrm{int}}$. By~\eqref{eq:finalE} all class sizes with this $c$ satisfy the conclusion if
\[
 (1-c)r+e+2t_{\mathrm{int}}^2/3+B/n^2\le0.0075.
\]
For each $c$ not settled by this test, let $an$ range from $cn$ to $\lfloor(n-cn)/2\rfloor$ and put $b=1-a-c$. Exclude triples violating~\eqref{eq:refined}. For the rest use the first cut bound in Lemma~\ref{lem:cut}, with $K$ replaced by $K_1$ in $W_0$. If $b>b_*$, the class of mass $b$ must have role~$2$, so only the middle row of the table in Section~\ref{sec:flow} applies. Check that $G$ exceeds every applicable upper bound, ruling out the triple.

The script \texttt{verify\_intervals.py} checks each row independently of the parameter search. It can check a whole interval of $a$ at once. At fixed $c$ both $G$ and the difference between the left and right sides of~\eqref{eq:refined} are concave in $a$ after substituting $b=1-a-c$. Their minima on an interval occur at its endpoints. In the cut inequality for $H\ge0$ one may decrease $k$ and increase the denominator of the quadratic terms, since $H+j\ge0$. For example, to bound $D(a,b,z)$ one uses the upper endpoint of $b$ and the lower endpoint of $a$ in $k_0-e/a$, and the upper endpoint of $a$ in the denominators. Inconclusive intervals are bisected.

When solving~\eqref{eq:smalltu} for $c>P$, the verifier moves $e$ to the left and squares. The larger root is at least $e/(c-P)$, so it also covers $(c-P)t\le e$. Since $nt$ counts vertices and $n^2H$ is a difference of pair counts, upper bounds on $nt$ and $(10^6n)^2H$ may be rounded down. For $n\ge1000$ we work with real masses and round upper bounds on roots upwards.

The $4\,574$ rows found by \texttt{classes.cpp} cover $123\,671$ values of $K$ counted over the orders. Of the $35\,981\,523$ class-size triples counted with multiplicity, the first test accepts $1\,638\,671$, the refined inequality excludes $3\,495\,193$ and the cut bounds exclude the remaining $30\,847\,659$. Each triple is counted under the first test that certifies its entire block. A block excluded by the cut bounds may contain individual triples that already violate~\eqref{eq:refined}. The supplement describes the integer arithmetic.

\subsection{A uniform choice for larger orders}
Direct evaluation for $1000\le n\le9999$ shows that $(P(n)-g(n))/n^2$ attains its maximum $2555/4787344$ at $n=1094$. For $n\ge10000$, Lemma~\ref{lem:rec} bounds this ratio by $(1+\log_3 n)/(8n)$, which is decreasing. Thus $B_0\le B_*=0.000534$ for all $n\ge1000$. Use
\[
 d=0.015,\ h=0.0026,\ l=0.0176,\ j=0.0116,\quad
 A_0=0.2575,\quad D=0.000542,\quad\theta=0.0545.
\]
The parameter conditions of Lemma~\ref{lem:rect}, including~\eqref{eq:rect1} and the discriminant test, are checked in \texttt{check\_constants.py}. Put $\lambda=K/(B_*n^2)$, so $0\le\lambda\le1$ and the score term is at most $V_0=B_*n^2(1-\lambda)$. Each vertex set aside costs more than $n^2d^2/2$ in this term. For any ordinary pair failing the score-difference test, $\rho_u,\rho_v$ have opposite signs and $|\rho_u\rho_v|\ge d(2(j-h)-d)$, since $2(j-h)>d$. Counting exceptional pairs as above, the actual masses $r_{\rm act}$ of vertices set aside and $e_{\rm act}$ of exceptional pairs satisfy
\[
 r_{\rm act}\le\frac{2B_*(1-\lambda)}{nd^2},\qquad
 e_{\rm act}\le\frac{3B_*\lambda}{nh}+
 \left(\frac{B_*(1-\lambda)}{nd(2(j-h)-d)}\right)^2.
\]
Centring the score integral as above gives the bound $\sqrt{V_0/(2n^3)}$, the same coefficient as in~\eqref{eq:smalltu}. Substituting $n\ge1000$ in these estimates allows us to take
\[
 r=0.00475(1-\lambda),\quad
 e=e_1=e_2=0.000617\lambda+0.000141(1-\lambda)^2,\quad
 \sigma=0.000517\sqrt{1-\lambda}.
\]
Here $Y=0.312$, $R=0.202$ and $(K+10V_0)/n^3\le11B_*/1000$, so we use the second bound of Lemma~\ref{lem:cut} with $k=0.399-b-r$ and $W=0.312e+11B_*/1000$.

Since $1-0.6105(n-1)/n\le0.3905$, the class of role~$2$ has mass at least $0.219$. The other two classes each have mass at least $0.223$ by Section~\ref{sec:flow}, so $c\ge0.219$. We use $\max(a,1/2-c)\le0.391$, $J_*\le0.00214$ and $R/3.8\le0.053158$. The accompanying script \texttt{verifyclasses.py} uses integer arithmetic, rounding upper bounds up and lower bounds down in units of $10^{-6}$. Partition $[0,1]$ for $\lambda$ into 20 equal intervals. Take upper bounds for $r,\sigma$ and the two summands of $e$ separately. On each interval $P=0.3045+r<0.318<1/3\le b$, so $Z^\prime=F_0$.

To check the class sizes, cover $0.219\le c\le0.318$, $c\le a\le(1-c)/2$ by squares of side $0.001$ and use $b=1-a-c\ge a$ to bound $b$. Use the lower endpoints for $a,b$ and the upper endpoint for $c$ in $a(b-c)/2$. In the upper bounds use the lower endpoint of each subtracted variable and the upper endpoint of each multiplier of a nonnegative quantity. For $D(a,b,z)$ take the upper endpoints for $a,b,z$ and the lower endpoint for $c$. This is valid by testing $H\ge0$, since the left side in the second bound of Lemma~\ref{lem:cut} decreases in $a,b$, and increasing $z$ enlarges the allowed interval of $j$. Roots are bounded using integer square roots. Discard a square if the lower bound for $G$ exceeds the right side of~\eqref{eq:easyflow} by more than $0.00005$. If the lower bound for $b$ exceeds $0.391$, only the middle row of the table applies. On every remaining square the lower bound for $G$ exceeds each applicable upper bound by at least $0.0008$.

This proves $c\ge0.318>P$. Replacing $c$ by $0.318$ in~\eqref{eq:smalltu} and~\eqref{eq:finalE} now gives $E\le0.004008$ on all $20$ intervals. Hence $E+B_0\le0.004008+0.000534<0.0075$, as required.

\end{document}